\documentclass[10pt,reqno]{amsart}

\usepackage[T1]{fontenc}
\usepackage[utf8]{inputenc}
\usepackage{lmodern}
\usepackage{amsmath,amssymb,amsthm,mathtools,mathrsfs}
\usepackage{cite}
\usepackage{enumerate}
\usepackage{microtype}
\usepackage[
colorlinks=true,
linkcolor=blue,
citecolor=black,
urlcolor=black,
]{hyperref}

\numberwithin{equation}{section}

\newtheorem{theorem}{Theorem}[section]
\newtheorem{proposition}[theorem]{Proposition}
\newtheorem{lemma}[theorem]{Lemma}
\newtheorem{corollary}[theorem]{Corollary}

\theoremstyle{definition}

\theoremstyle{remark}
\newtheorem{remark}[theorem]{Remark}
\theoremstyle{plain}
\newtheorem{problem}{Problem}
\allowdisplaybreaks[1]
\newcommand{\K}{\mathbb K}
\newcommand{\E}{\mathbb E}
\DeclareMathOperator{\tr}{tr}
\DeclareMathOperator{\rank}{rank}
\DeclareMathOperator{\ran}{ran}
\DeclareMathOperator{\dist}{dist}

\newcommand{\Span}{\operatorname{span}}

\title[Slow Hilbertian distortion and approximation]{Slow Hilbertian distortion, finite-dimensional decompositions, and hereditary approximation}

\author{Jiaxing Guo}
\address[J. Guo]{School of Mathematics and Physics, North China Electric Power University, Baoding 071003, China}
\email{jiaxingg38@gmail.com}

\author[Longfa Sun]{Longfa Sun}
\address[L. Sun]{Hebei Key Laboratory of Physics and Energy Technology, School of Mathematics and Physics, North China Electric Power University, Baoding 071003, China}
\email{sun.longfa@ncepu.edu.cn}

\author{Yinghua Sun}
\address[Y. Sun]{School of Mathematical Sciences, Xiamen University, Xiamen 361005, China}
\email{sunak87@163.com}

\thanks{
This work is supported by the Fundamental Research Funds for the Central Universities (Grant No. 2025MS178).}

\date{}

\keywords{Approximation property, finite-dimensional decomposition, Banach--Mazur distance, finite-rank projections}
\subjclass[2020]{Primary 46B15; Secondary 46B07, 46B28}
\begin{document}

\begin{abstract}
Let $d_n(V)$ be the supremum of the Banach--Mazur distances from the $n$-dimensional subspaces of $V$ to $\ell_2^n$. We answer two questions of Johnson and Szankowski in the negative. For every positive sequence $g(n)\to\infty$ we construct a separable reflexive space $X$ of type $2$ such that
\[
 d_n(S)\to\infty,\quad d_n(S)=o(g(n))\quad(S=X,X^*).
\]
Neither $X$ nor $X^*$ admits a finite-dimensional decomposition (FDD), although all their subquotients have the metric approximation property and, for each $\lambda>1$, the $\lambda$-uniform approximation property with a common rank bound.

We also construct a separable reflexive space $Y$ with a $1$-unconditional FDD and a closed subspace $F$ such that $F$ and $F^*$ fail the compact approximation property. The four spaces $Y,F,Y^*,F^*$ have the same order of distortion. For each $S\in\{Y,F,Y^*,F^*\}$ we have
\[
 d_n(S)=o((\log\log n)^{1+\varepsilon})\quad(\varepsilon>0).
\]
In particular, $d_n(Y)=o(\log n)$ does not imply the hereditary approximation property.
\end{abstract}

\maketitle

\section{Introduction}
In a separable Hilbert space the partial sums of an orthonormal expansion give finite-rank orthogonal projections converging strongly to the identity. Each closed subspace has its own orthonormal basis and hence its own such projections. For a Banach space whose finite-dimensional subspaces are nearly Euclidean, we ask two questions. Can the identity be approximated strongly by compatible finite-rank projections? On every closed subspace, can the identity be approximated uniformly on compact sets by finite-rank operators?

To measure the departure from Hilbert space geometry, we put
\[
 d_n(V):=\sup_{\substack{E\subset V\\\dim E=n}}d(E,\ell_2^n),
 \quad d(E,F):=\inf_{T:E\simeq F}\|T\|\|T^{-1}\|.
\]
Here $1\le n\le\dim V$ and the infimum runs over linear isomorphisms. A Banach space $V$ is isomorphic to a Hilbert space precisely when $\sup_n d_n(V)<\infty$. We are interested in the case in which $d_n(V)$ tends to infinity slowly.

A Banach space $V$ has the \emph{approximation property} (AP) if for every compact set $K\subset V$ and every $\varepsilon>0$ there is a finite-rank operator $T$ on $V$ such that
\[
 \sup_{x\in K}\|Tx-x\|<\varepsilon .
\]
If the same norm bound for $T$ works for all $K$ and $\varepsilon$, then $V$ has the bounded approximation property (BAP). The bound $\|T\|\le1$ corresponds to the metric approximation property (MAP). Replacing finite-rank operators by compact operators in the definition of AP yields the compact approximation property (CAP). A space has the \emph{hereditary approximation property} (HAP) if every closed subspace has AP. Enflo \cite{Enflo} constructed a separable reflexive space without AP. Szankowski \cite{Szankowski78} found a subspace without AP in each $\ell_p$, $1\le p<2$, although $\ell_p$ itself has MAP.

A \emph{finite-dimensional decomposition} (FDD) of $V$ is a sequence $(E_j)$ of finite-dimensional subspaces such that each $x\in V$ has a unique norm-convergent expansion $x=\sum_jx_j$ with $x_j\in E_j$. The partial sum projections $P_i$ are uniformly bounded and satisfy $P_iP_j=P_{\min(i,j)}$. The FDD is $1$-unconditional if multiplying the $x_j$ by scalars of modulus one preserves the norm of every finite sum. Johnson, Rosenthal and Zippin \cite{JRZ} showed that if $V^*$ admits an FDD, then so does $V$. Szarek \cite{Szarek} constructed a space with an unconditional FDD but no Schauder basis. Read \cite{Read} obtained a space with commuting, uniformly bounded finite-rank approximations to the identity but no FDD (see also \cite{CK}).

Under suitable geometric assumptions both HAP and an FDD are possible even when $d_n$ is unbounded. Johnson \cite{Johnson80} constructed non-Hilbertian spaces with HAP by controlling the geometry of suitable finite-codimensional subspaces. In some examples every subspace of every quotient has a Schauder basis \cite{JS}. Weak Hilbert spaces have HAP by a theorem of Pisier \cite{PisierWH}. In the separable case they also have an FDD by a result of Maurey and Pisier \cite{Mascioni} (see \cite{JS}). On the other hand, Casazza, Garc\'ia and Johnson \cite{CGJ} constructed a space without AP in which, for each $n$, the $n$-dimensional subspaces of a suitable finite-codimensional subspace are uniformly Euclidean.

Johnson and Szankowski \cite{JS} imposed a condition on \emph{all} $n$-dimensional subspaces. They proved that an inverse-Ackermann-type bound on $d_n(V)$ ensures uniform approximation on every closed subspace, with a common rank bound. They also constructed non-Hilbertian spaces with a symmetric basis and arbitrarily slow growth of $d_n$. For twisted Hilbert spaces see Morales and Su\'arez de la Fuente \cite{MS}. The approximating operators in the first result need not be projections. The sufficient condition of Johnson and Szankowski for HAP is far below logarithmic growth. Johnson and Szankowski asked the following questions.

\begin{problem}[{\cite[Question~11]{JS}}] \label{prob:fdd}
Suppose $X$ is separable. Does sufficiently slow divergence of $d_n(X)$ force $X$ to admit an FDD?
\end{problem}
\begin{problem}[{\cite[Question~12]{JS}}]\label{prob:hap}
Does every Banach space $X$ satisfying $d_n(X)=o(\log n)$ have HAP?
\end{problem}

\subsection{Two counterexamples}
We answer both questions in the negative over $\K=\mathbb R$ and $\K=\mathbb C$. In the first example we control the distortion even on finite-dimensional subquotients. A subquotient of $V$ is a quotient $M/N$ with its quotient norm, where $N\subset M\subset V$ are closed. Put
\[
 \Delta_n(V):=\sup\{d(E,\ell_2^{\dim E}):E\text{ is a subquotient of }V,\ 1\le\dim E\le n\}.
\]
Taking $N=\{0\}$ yields $d_n(V)\le\Delta_n(V)$. For $K\ge1$ put
\[
 \mathcal P_K(V)=\{P\in\mathcal L(V):P^2=P,\ \rank P<\infty,\ \|P\|\le K\}.
\]

For $\lambda\ge1$, a family of spaces has the $\lambda$-uniform approximation property ($\lambda$-UAP) with a common rank bound if for each $n$ there is an integer $m_\lambda(n)$ such that for every member $Q$ and every $n$-dimensional subspace $E\subset Q$ some operator $T:Q\to Q$ satisfies
\[
 T|_E=I_E,\quad \|T\|\le\lambda,\quad \rank T\le m_\lambda(n).
\]
The next theorem answers Problem~\ref{prob:fdd}. In the example all subquotients have this uniform approximation property for each $\lambda>1$.

\begin{theorem}\label{main}
Let $g:\mathbb N\to(0,\infty)$ tend to infinity. There is a separable reflexive Banach space $X$ of type $2$ such that $X$ and $X^*$ have MAP and HAP and neither admits an FDD. For each $S\in\{X,X^*\}$ we have
\[
 d_n(S)\to\infty,\quad d_n(S)\le\Delta_n(S)=o(g(n)).
\]
For each such $S$ and every finite $K\ge1$, $I_S$ lies outside the weak operator closure of the absolutely convex hull of $\mathcal P_K(S)$. All subquotients of $X$ and $X^*$ have MAP. For every $\lambda>1$ they have the $\lambda$-UAP with a common rank bound.
\end{theorem}

The partial sum projections of an FDD would converge strongly to the identity. Here even absolutely convex combinations of uniformly bounded finite-rank projections cannot converge to the identity in the weak operator topology. In contrast, for fixed $n$ and $\lambda>1$ a single rank bound $m_\lambda(n)$ works on every subquotient of either space. The space $X$ is fixed as $\lambda\downarrow1$. In each of $X$ and $X^*$ there is a fixed finite-dimensional subspace for which the least possible rank tends to infinity as $\lambda\downarrow1$ (see the end of Section~\ref{sec:no-fdd}). Every quotient of either space has HAP, since each closed subspace of a quotient is itself a subquotient.

We now turn to the second question. Suppose that the ambient space has an FDD. How slowly can $d_n$ grow if some closed subspace fails AP? We shall obtain a single example with $d_n=o((\log\log n)^{1+\varepsilon})$ for every $\varepsilon>0$. For the two-sided estimates we use the following functions ($n\ge1$, $\rho>1$).
\begin{align*}
 L(n):=&1+\log\log(e^e+n),\\
 \Phi_\rho(n):=&L(n)(1+\log L(n))^2[1+\log(1+\log L(n))]^\rho,
 \quad \Phi:=\Phi_2 .
 \end{align*}
With $u=\log\log n$ one has $\Phi_\rho(n)\sim u(\log u)^2(\log\log u)^\rho$. We use $\Phi_2$ in the statement for simplicity.

The next result answers Problem~\ref{prob:hap} even when the ambient space has a $1$-unconditional FDD.

\begin{theorem}\label{thm:main}
There is a separable reflexive space $Y$ of type $2$ with MAP and a $1$-unconditional FDD. It contains a closed subspace $F$ such that both $F$ and $F^*$ fail CAP. For every $S\in\{F,F^*,Y,Y^*\}$ and $n\ge1$,
\[
       c\Phi(n)\le d_n(S)\le C\Phi(n)
\]
with absolute constants $c,C>0$.
\end{theorem}

Indeed, $\Phi(n)=o((\log\log n)^{1+\varepsilon})$ for every $\varepsilon>0$.

In particular, $d_n(Y)=o(\log n)$, yet $Y$ fails HAP. The lower estimate holds inside the same subspace $F$ in every dimension. For comparison, Anisca and Chlebovec \cite{AC} proved that if $V$ has cotype $2$ and $d_n(V)\ge c(\log n)^\beta$ for some $\beta>1$ and all large $n$, then $\ell_2(V)$ has a subspace without AP.

Reinov \cite{Reinov} asked whether a space without AP can have logarithmic upper bounds on the norms of projections onto its $n$-dimensional subspaces and on their Euclidean distances. For an operator $P$ write
\[
 \gamma_2(P)=\inf_{P=BA}\|A\|\|B\|,
\]
where the infimum runs over factorizations through a Hilbert space and is $+\infty$ if there are none. In Reinov's example one can choose the projections with $\gamma_2(P)\le C_\varepsilon(\log n)^{1+\varepsilon}$ for every $\varepsilon>0$ and $n\ge2$. Theorem~\ref{thm:main} and Maurey's extension theorem \cite{Maurey} answer both questions on the space $F$ with a smaller bound. Indeed, for each $n$-dimensional $E\subset F$ there is a projection $P:Y\to E$ with
\[
 \|P\|\le\gamma_2(P)\le C\,d(E,\ell_2^n)\le C'\Phi(n)
\]
(Corollary~\ref{cor:reinov}). Restricting $P$ to $F$ yields the required projection on $F$.

\subsection{Combining the two constructions}
Theorems~\ref{main} and~\ref{thm:main} separate HAP and the existence of an FDD in both directions among reflexive spaces with MAP. We can also make both properties fail while keeping the order of distortion in Theorem~\ref{thm:main}.

Let $D:[1,\infty)\to(0,\infty)$ be nondecreasing, tend to infinity and be continuously differentiable on a tail. Suppose that for some $B<\infty$,
\begin{equation}\label{eq:intro-profile}
 0\le\frac{uD'(u)}{D(u)}\le B\quad(u\text{ sufficiently large}),
 \quad \int^\infty\frac{\log u}{D(u)}\,du<\infty .
\end{equation}
In Theorem~\ref{thm:profiles} we obtain the conclusion of Theorem~\ref{thm:main} with $\Phi(n)$ replaced by $D(L(n))$ and with constants depending on $D$. The integral in \eqref{eq:intro-profile} ensures summability of the layer masses. For $\Phi_\rho$ this requires $\rho>1$ in our construction. We write $\asymp_D$ for two-sided estimates with constants depending only on $D$. The following theorem realizes the same rates on spaces without an FDD.

\begin{theorem}\label{thm:joint}
For every function $D$ satisfying the preceding assumptions there is a separable reflexive space $Z$ of type $2$ with a closed subspace $H$ such that $Z$ and $Z^*$ have MAP and $H$ and $H^*$ fail CAP. For each $S\in\{H,H^*,Z,Z^*\}$ we have
\[
 d_n(S)\asymp_D\Delta_n(S)\asymp_D D(L(n)).
\]
For every such $S$ and every finite $K\ge1$, $I_S$ lies outside the weak operator closure of the absolutely convex hull of $\mathcal P_K(S)$. In particular, none of the four spaces admits an FDD.
\end{theorem}

\subsection{Outline of the proofs}
Both constructions use differences of normalized traces on successive blocks, as in Enflo's construction \cite{Enflo}. We link successive layers by Walsh characters, following Davie \cite{Davie} and Casazza, Garc\'ia and Johnson \cite{CGJ}. Each link consists of a vector in one Walsh subspace and a weighted copy with opposite sign in the next layer. These links span the column space of a reweighted square-zero matrix (Proposition~\ref{prop:link-columns}). The same block form, up to signs and weights, occurs in Cai and Sun \cite{CS}, who constructed in their Theorem~1.1 a pair failing AP even though the ambient space, the subspace and the quotient all have MAP. Here signed permutations and interpolation allow us to estimate distortion on the link span itself.

We begin in Section~\ref{sec:common} with estimates on subspaces and subquotients. By Lemma~\ref{lem:subquotient-comparison}, for every infinite-dimensional reflexive space $S$ we have
\[
 d_{\lfloor\sqrt n\rfloor}(S)\le d_n(S^*)\le
 \Delta_n(S^*)=\Delta_n(S)\le d_{n^2}(S).
\]
The constant one in the last inequality allows us to pass from nearly Euclidean subspaces to nearly Euclidean subquotients. For the rates $D(L(n))$ the changes of dimension preserve the order of growth.

We prove Theorem~\ref{thm:main} in Section~\ref{sec:no-cap}, before introducing the auxiliary norms needed to exclude an FDD. Since the layer masses are summable, the trace differences define a functional on $\mathcal L(F)$. The estimate that gives the lower bound on $d_n(F)$ also shows that this functional vanishes on compact operators (cf.~Figiel's observation in \cite{JS76}). Transposing the series gives a functional separating $I_{F^*}$ from the compact operators on $F^*$.

In Section~\ref{sec:no-fdd} the masses have divergent sum. This allows us to approximate the identity by finite-rank multipliers of norm tending to one. For projections of bounded norm the rigidity estimates of Szarek \cite{Szarek} force the normalized traces to be uniformly close to $\{0,1\}$ on late links. We apply Read's two-point argument \cite{Read} to these traces. Their linearity and weak operator continuity allow us to separate the identity from the entire absolutely convex hull. For the common rank bounds we combine the averaging method of Lindenstrauss and Tzafriri \cite{LT}, as developed in \cite{JS}, with an ultraproduct argument.

Finally, in Section~\ref{sec:joint} we prove Theorem~\ref{thm:joint} by taking a direct sum. For a projection $P$ the first diagonal block $T$ satisfies $T-T^2=P_{12}P_{21}$. Following \cite{Szarek}, we use this factorization through the second summand. Choosing that summand to have smaller distortion preserves the separation on the sum.

We use dimensions, ranks and traces over $\K$ unless we specify a realification. Dual functionals are $\K$-linear and $\langle u,v\rangle=v^*u$ in Euclidean coordinates. Walsh matrices have real entries and act $\K$-linearly. Rademacher signs take values in $\{-1,1\}$. Logarithms are natural. We indicate dependence of a constant on a parameter when it matters.

\section{Interpolation and the Walsh construction}\label{sec:common}

\subsection{Euclidean norms, subquotients and type}\label{sec:interpolation}

We first compare subspaces and subquotients with Euclidean spaces. The same contraction between two families of contact points will be used in both comparisons.

\begin{lemma}\label{lem:contact-points}
Let $E$ be a normed space of dimension $p\ge1$ over $\K$. There is a Euclidean norm $|\cdot|$ on $E$ such that
\[
 a:=\min_{|z|=1}\|z\|_E,\quad b:=\max_{|z|=1}\|z\|_E,\quad
 \frac{b}{a}=d(E,\ell_2^p).
\]
In orthonormal coordinates for this norm there are Euclidean unit vectors $u_1,\ldots,u_s$ and $v_1,\ldots,v_h$ with $\|u_j\|_E=a$ and $\|v_i\|_E=b$, and positive weights $c_j,t_i$ such that
\begin{equation}\label{eq:layer-contact}
 \sum_{j=1}^s c_j u_j u_j^*=\sum_{i=1}^h t_i v_i v_i^*,\quad
 \sum_{j=1}^s c_j=\sum_{i=1}^h t_i=1 .
\end{equation}
We may take $s\le p^2$ and, over $\mathbb R$, $s\le p(p+1)/2$. For these choices there is a scalar contraction $T:\ell_2^s\to\ell_2^h$ of rank at most $p$ with
\begin{equation}\label{eq:contact-contraction}
 \sum_{j=1}^s T_{ij}\sqrt{c_j}\,u_j=\sqrt{t_i}\,v_i\quad(1\le i\le h).
\end{equation}
\end{lemma}

\begin{proof}
Over $\mathbb R$, \eqref{eq:layer-contact} is the contact-point form of Ader's characterization in \cite[Theorem~1.2(iii)]{GK}, with outer and inner radii $1/a$ and $1/b$. We prove the assertion over both fields.

The infimum of $b/a$ over Euclidean norms is $d(E,\ell_2^p)$, by pulling back the norm of $\ell_2^p$. Fix a Euclidean norm $|\cdot|_0$ with $\alpha|\cdot|_0\le\|\cdot\|_E\le\beta|\cdot|_0$, where $\alpha,\beta>0$. Normalize each comparison form to have smallest eigenvalue one relative to $|\cdot|_0$. By testing on unit eigenvectors for the extreme eigenvalues, we obtain $b\ge\alpha$ and $a\le\beta/\sqrt{\lambda_{\max}}$. The largest eigenvalues are uniformly bounded along a minimizing sequence. An optimal form exists by compactness.

In orthonormal coordinates for this form let
\[
 U:=\{z:|z|=1,\ \|z\|_E=a\},\quad W:=\{z:|z|=1,\ \|z\|_E=b\}.
\]
The convex hulls of $\{uu^*:u\in U\}$ and $\{vv^*:v\in W\}$ are compact by Carath\'eodory's theorem. If they were disjoint, strict separation in the real space of self-adjoint matrices, with the trace inner product, would yield a self-adjoint $D$ with
\[
 u^*Du<0<v^*Dv\quad(u\in U,\ v\in W).
\]
Here we subtract a scalar multiple of $I$ from the separating matrix since both hulls have trace one. For small $t>0$ the form $I+tD$ is positive definite. On the Euclidean unit sphere put
\[
 f_t(z)=\frac{\|z\|_E}{\sqrt{1+tz^*Dz}}.
\]
Whenever $z^*Dz<0$ we have $f_t(z)>a$. On the compact set where $z^*Dz\ge0$, the minimum of $\|z\|_E$ exceeds $a$ since this set misses $U$. By uniform convergence, $\min f_t>a$ for all small $t>0$. The same argument for the maximum, with opposite sign conditions and the maximizing set $W$, shows that $\max f_t<b$. Hence $\max f_t/\min f_t<b/a$, a contradiction.

Expressing a common point as a convex combination in each hull, we obtain \eqref{eq:layer-contact}. The bounds on $s$ follow from Carath\'eodory's theorem since the trace-one hyperplane has real dimension $p^2-1$ over $\mathbb C$ and $p(p+1)/2-1$ over $\mathbb R$.

Let $A$ and $C$ have rows $\sqrt{c_j}\,u_j^{\mathsf T}$ and $\sqrt{t_i}\,v_i^{\mathsf T}$, respectively. Transposing \eqref{eq:layer-contact}, we obtain
\[
 A^*A=\sum_j c_j\overline{u_j}u_j^{\mathsf T}
 =\sum_i t_i\overline{v_i}v_i^{\mathsf T}=C^*C.
\]
Thus $\|Az\|_2=\|Cz\|_2$ for every $z\in\K^p$. The map $Az\mapsto Cz$ is a well-defined isometry on $\ran A$. We extend it by zero on $(\ran A)^\perp$ to obtain a contraction $T$ of rank at most $p$ with $TA=C$, as required in \eqref{eq:contact-contraction}.
\end{proof}

The interpolation parameter tends to zero as the layer index tends to infinity. We normalize the quadratic $K$-functional so that the constants below are independent of this parameter.

\begin{lemma}\label{layer-local}
Equip a finite-dimensional space $V$ over $\K$ with a norm $\|\cdot\|_V$ and a Hilbert norm $H$. For $0<\theta<1$ let
\[
 K(t,x)=\inf_{a+b=x}\bigl(H(a)^2+t^2\|b\|_V^2\bigr)^{\frac{1}{2}},
 \quad
 N(x)^2=2\theta(1-\theta)\int_0^\infty
                   K(t,x)^2t^{-2\theta}\,\frac{dt}{t}.
\]
Then $N$ is a norm and $N(x)\le H(x)^{1-\theta}\|x\|_V^\theta$. If $\|\cdot\|_V\le\sqrt3 H$, then $\|x\|_V\le\sqrt6\,N(x)$ for all $x\in V$. Every $p$-dimensional subspace $E$ of $(V,N)$, $p\ge1$, satisfies
\[
                    d(E,\ell_2^p)\le p^{\frac{\theta}{2}}.
\]
\end{lemma}
\begin{proof}
Splitting the integral at $A/C$ for $A,C>0$, we obtain
\begin{equation}\label{eq:layer-min-integral}
 2\theta(1-\theta)\int_0^\infty\min(A,tC)^2 t^{-2\theta}\,\frac{dt}{t}
 =A^{2(1-\theta)}C^{2\theta}.
\end{equation}
Since $K(t,x)\le\min\{H(x),t\|x\|_V\}$, this proves the upper estimate. For each $t>0$, $K(t,\cdot)$ is the quotient norm induced by addition on $(V,H)\oplus_2(V,t\|\cdot\|_V)$. Hence $N$ is a norm by the $L_2$ triangle inequality, since $K(t,x)$ is nondecreasing in $t$ and positive for $x\ne0$. If $\|\cdot\|_V\le\sqrt3H$, we apply Cauchy--Schwarz to each decomposition of $x$ to obtain
\[
 K(t,x)\ge\frac{\|x\|_V}{\sqrt{3+t^{-2}}}
          \ge\frac{\|x\|_V}{\sqrt2}\min(3^{-\frac{1}{2}},t).
\]
By \eqref{eq:layer-min-integral}, $N(x)^2\ge 3^{-(1-\theta)}\|x\|_V^2/2\ge\|x\|_V^2/6$.

For tuples $\mathbf x=(x_j)_{j=1}^s$ write $\|\mathbf x\|_{2,V}^2=\sum_j\|x_j\|_V^2$, and similarly for $H$ and $N$. The quadratic functional $K_s$ for the two tuple norms satisfies $K_s(t,\mathbf x)^2=\sum_j K(t,x_j)^2$ since the entries can be decomposed independently. Its normalized integral is therefore $\|\mathbf x\|_{2,N}^2$.

Let $T=(t_{ij}):\ell_2^s\to\ell_2^h$ be a scalar contraction of rank at most $p$. Acting on tuples by $(T\mathbf x)_i=\sum_j t_{ij}x_j$, it is contractive at the Hilbert endpoint. At the other endpoint, we use Cauchy--Schwarz and the singular value bound to obtain
\[
 \|T\mathbf x\|_{2,V}\le
 \biggl(\sum_{i,j}|t_{ij}|^2\biggr)^{\frac{1}{2}}\|\mathbf x\|_{2,V}
 \le\sqrt p\,\|\mathbf x\|_{2,V}.
\]
Applying $T$ to each decomposition, we obtain $K_h(t,T\mathbf x)\le K_s(\sqrt p\,t,\mathbf x)$. Integrating and substituting $u=\sqrt p\,t$, we obtain
\begin{equation}\label{eq:layer-tuple-norm}
 \|T\mathbf x\|_{2,N}^2\le p^\theta\|\mathbf x\|_{2,N}^2.
\end{equation}

We apply Lemma~\ref{lem:contact-points} to $E$ with its norm $N$. Combining \eqref{eq:contact-contraction} and \eqref{eq:layer-tuple-norm}, we obtain
\[
 b^2=\sum_i t_i N(v_i)^2\le p^\theta\sum_j c_jN(u_j)^2=p^\theta a^2 .
\]
Hence $d(E,\ell_2^p)=b/a\le p^{\theta/2}$.
\end{proof}

For a quotient we need to lift only the contact points at which the norm attains its minimum.

\begin{lemma}\label{lem:subquotient-comparison}
Let $V$ be an infinite-dimensional Banach space. For every $n\ge1$,
\begin{equation}\label{eq:subquotient-comparison}
             d_n(V)\le \Delta_n(V)\le d_{n^2}(V).
\end{equation}
If $V$ is reflexive, then $\Delta_n(V^*)=\Delta_n(V)$ and
\begin{equation}\label{eq:dual-comparison}
       d_{\lfloor\sqrt n\rfloor}(V)\le d_n(V^*)\le d_{n^2}(V).
\end{equation}
\end{lemma}
\begin{proof}
Taking $N=\{0\}$, we have $d_n(V)\le\Delta_n(V)$. Also $d_n(V)$ is nondecreasing, by restricting Euclidean comparisons from larger subspaces.

Let $q:M\to E=M/N$ be the quotient map, with $M\subset V$ and $1\le p=\dim E\le n$. Use the notation of Lemma~\ref{lem:contact-points} for $E$. Given $\eta>0$, lift each $u_j$ to $x_j\in M$ with $\|x_j\|\le a+\eta$. Their span $G$ has dimension at most $s\le p^2$, so it admits a Hilbert norm satisfying $\|x\|\le |x|_G\le d_{n^2}(V)\|x\|$. Put $z_i=\sum_j T_{ij}\sqrt{c_j}\,x_j$. By \eqref{eq:contact-contraction}, $qz_i=\sqrt{t_i}\,v_i$. Since $\|qz_i\|_E\le\|z_i\|\le |z_i|_G$ and $T$ acts contractively on Hilbert space tuples,
\[
 b^2=\sum_i\|qz_i\|_E^2\le\sum_i|z_i|_G^2
     \le\sum_j c_j |x_j|_G^2
\le d_{n^2}(V)^2(a+\eta)^2.
\]
Letting $\eta\downarrow0$, we obtain $d(E,\ell_2^p)=b/a\le d_{n^2}(V)$. Taking the supremum over $E$ proves \eqref{eq:subquotient-comparison}. Over $\mathbb R$, the bound $s\le p(p+1)/2$ in Lemma~\ref{lem:contact-points} yields the sharper estimate $\Delta_n(V)\le d_{n(n+1)/2}(V)$.

By Hahn--Banach, $(M/N)^*=N^\perp/M^\perp$ isometrically, with annihilators taken in $V^*$. Taking adjoints of isomorphisms from $E$ onto $\ell_2^p$, we obtain $d(E^*,\ell_2^p)\le d(E,\ell_2^p)$. The reverse inequality follows by applying this to $E^*$, whence $\Delta_n(V)\le\Delta_n(V^*)$. For reflexive $V$ the reverse inequality follows on interchanging $V$ and $V^*$. Thus $d_n(V^*)\le\Delta_n(V)\le d_{n^2}(V)$. Applying this to $V^*$ at $k=\lfloor\sqrt n\rfloor$, we obtain $d_k(V)\le d_{k^2}(V^*)\le d_n(V^*)$.
\end{proof}

For comparison, Pisier's estimate implies $\Delta_n(V)\le2d_n(V)$ for real $V$. Indeed, for the supremum $e_n(V)$ of $\|A\otimes I_V\|$ on $\ell_2(V)$ over contractions $A$ on $\ell_2$ of rank at most $n$, we have by \cite[(6) and Theorem~5.2]{dLdS} $d_n(V)\le e_n(V)\le2d_n(V)$. If $E=M/N$ has dimension $p\le n$, by lifting coordinates within a factor $1+\eta$ and letting $\eta\downarrow0$ we obtain $\ell_2(E)=\ell_2(M)/\ell_2(N)$ isometrically. Thus $d(E,\ell_2^p)\le e_p(E)\le e_p(V)\le2d_n(V)$.

In particular, if $d_{n^2}(V)\lesssim d_n(V)$ for all $n$, Lemma~\ref{lem:subquotient-comparison} gives $d_n(V)\asymp d_n(V^*)\asymp\Delta_n(V)$ for infinite-dimensional reflexive $V$. We shall use the following formulation.

\begin{corollary}\label{cor:transfer}
Let $V$ be infinite dimensional and reflexive and let $f$ be a positive sequence with $f(\lfloor\sqrt n\rfloor)\asymp f(n)\asymp f(n^2)$. If $d_n(V)\asymp f(n)$, then
\[
 d_n(V^*)\asymp\Delta_n(V^*)=\Delta_n(V)\asymp f(n).
\]
\end{corollary}
\begin{proof}
By Lemma~\ref{lem:subquotient-comparison}, $d_n(V^*)$ and $\Delta_n(V)$ both lie between $d_{\lfloor\sqrt n\rfloor}(V)$ and $d_{n^2}(V)$.
\end{proof}

Let $T_2(V)$ denote the least $T$ such that every finite family $(x_j)$ in $V$ satisfies
\[
 \left(\mathbb E\left\|\sum_j\varepsilon_j x_j\right\|^2\right)^{\frac{1}{2}}
       \le T\left(\sum_j\|x_j\|^2\right)^{\frac{1}{2}},
\]
where the $\varepsilon_j$ are independent symmetric signs. We say that $V$ has type $2$ if $T_2(V)<\infty$. The following estimate will ensure a common type $2$ constant for all layers.

\begin{lemma}\label{lem:layer-type}
Let $N$ be the norm in Lemma~\ref{layer-local}, with $V=\K^m$ and $\|\cdot\|_V=\|\cdot\|_\infty$. Then
\[
        T_2(V,N)\le \bigl(C\sqrt{\log(2m)}\bigr)^\theta
\]
with an absolute constant $C$.
\end{lemma}
\begin{proof}
On the uniform probability space $\Omega=\{-1,1\}^s$ put $R\mathbf x=\sum_{j=1}^s\varepsilon_j x_j$. By orthogonality $R$ has norm one from $\ell_2^s(V,H)$ to $L_2(\Omega;V,H)$. To estimate the other endpoint, suppose $\max_i\sum_j|x_j(i)|^2\le b^2$ with $b>0$. We apply \cite[Theorem~2]{Hoeffding} to the real and imaginary parts in each coordinate at level $v/\sqrt2$ to obtain
\[
 \mathbb P\{\|R\mathbf x\|_\infty>v\}
 \le \min\{1,4m\exp(-\frac{v^2}{4b^2})\}\quad(v>0).
\]
Integrating with $v=\sqrt u$ and splitting at $u_0=4b^2\log(4m)$, we have
\begin{equation}\label{eq:layer-sign-maximum}
 \mathbb E\|R\mathbf x\|_\infty^2
 \le u_0+4m\int_{u_0}^\infty e^{-\frac{u}{4b^2}}\,du
 =4b^2(\log(4m)+1).
\end{equation}
With $b^2=\sum_j\|x_j\|_\infty^2$ we obtain the endpoint bound $M=C\sqrt{\log(2m)}$. For any decomposition $\mathbf x=\mathbf a+\mathbf b$, the two endpoint estimates imply
\[
 \mathbb E K(t,R\mathbf x)^2
 \le\mathbb E H(R\mathbf a)^2+t^2\mathbb E\|R\mathbf b\|_\infty^2
 \le\sum_j\bigl(H(a_j)^2+M^2t^2\|b_j\|_\infty^2\bigr).
\]
Taking the infimum in each coordinate, we obtain $\sum_jK(Mt,x_j)^2$ on the right. Normalized integration with $u=Mt$ yields
\[
 \mathbb E N(R\mathbf x)^2\le M^{2\theta}\sum_{j=1}^s N(x_j)^2.
\]
\end{proof}

For a bounded real-linear operator $U$ between complex Banach spaces put
\begin{equation}\label{eq:linear-part}
 U_{\mathrm c}x=\frac{1}{2}\bigl(Ux-iU(ix)\bigr).
\end{equation}
Then $U_{\mathrm c}$ is complex linear, has norm at most $\|U\|$ and agrees with $U$ on every complex subspace on which $U$ is complex linear. Since $\ran U_{\mathrm c}\subset\Span_{\mathbb C}(\ran U)$, its complex rank is at most the real rank of $U$.

\subsection{Walsh projections and the matrix of linked columns}\label{sec:common-walsh}\label{sec:common-links}

Both constructions start with an increasing sequence of positive integers $h_k$. Let
\[
 r_0:=0,\quad r_k:=2^{h_k},\quad m_k:=2r_k\quad(k\ge1).
\]
Let $G_k$ be pairwise disjoint copies of the additive group $\mathbb F_2^{\,1+h_k}$, so that $|G_k|=m_k$. For $s\in G_k$ define the normalized Walsh vector
\[
 w_s(x)=m_k^{-\frac{1}{2}}(-1)^{s\cdot x},\quad x\in G_k.
\]
Here $s\cdot x$ is the dot product modulo two. For $s\ne t$, translation by $y$ with $(s+t)\cdot y=1$ changes the sign of $w_sw_t$, so the Walsh vectors form an orthonormal basis of $\ell_2(G_k;\K)$. We need simultaneous entrywise estimates for two projections within a layer and an isometry between successive layers.

\begin{lemma}\label{lem:random}
For each $k\geq1$ there exist orthogonal projections $P_k,Q_k$ on $\ell_2(G_k;\K)$, with mutually orthogonal ranges $R_k=\ran P_k$ and $S_k=\ran Q_k$, satisfying
\begin{equation}\label{eq:ranks}
 \rank P_k=r_k,\quad \rank Q_k=r_{k-1},
\end{equation}
and, for $D\in\{P_k,Q_k\}$ of nonzero rank $d$,
\begin{equation}\label{eq:flat-projection}
 D_{ii}=\frac{d}{m_k},\quad
 |D_{ij}|\leq\frac{\sqrt{48d\log m_k}}{m_k}
 \quad (i\neq j).
\end{equation}
The ranges have orthonormal bases of normalized real Walsh characters. After these projections have been chosen, one can choose surjective linear isometries $U_k:R_k\to S_{k+1}$ taking the selected Walsh basis to a signed permutation of the next selected basis, such that, on setting $V_k=U_kP_k$, one has
\begin{equation}\label{eq:cross-max}
 \max_{i\in G_{k+1},\,j\in G_k}|(V_k)_{ij}|
 \leq\frac{\sqrt{48r_k\log(m_km_{k+1})}}
              {\sqrt{m_km_{k+1}}}.
\end{equation}
In particular, $V_k^*V_k=P_k$ and $V_kV_k^*=Q_{k+1}$.
\end{lemma}

\begin{proof}
Fix a layer of size $m=m_k$. In a uniformly random ordering of its Walsh basis, take the first $r_k$ vectors for $R_k$ and the next $r_{k-1}$ for $S_k$. This is possible since $r_k+r_{k-1}\le m$. For either nonempty set $B$ of selected indices with $|B|=d$, the corresponding projection satisfies
\[
 D=\sum_{s\in B}w_sw_s^*,\quad
 mD_{ij}=\sum_{s\in B}(-1)^{s\cdot(i+j)},\quad D_{ii}=\frac{d}{m} .
\]
For $i\ne j$ the population contains equally many signs of each kind. Each $B$ is uniformly distributed among the $d$-subsets. The comparison for sampling without replacement in \cite[Theorem~4]{Hoeffding}, applied to $x\mapsto e^{\pm\lambda x}$ for $\lambda>0$, yields $\mathbb E e^{\pm\lambda mD_{ij}}\le(\cosh\lambda)^d\le e^{d\lambda^2/2}$. Applying Markov's inequality with $\lambda=u/d$ to both signs, as in \cite[Theorem~1]{Hoeffding}, yields
\[
 \mathbb P\{|mD_{ij}|>u\}\le 2\exp(-\frac{u^2}{2d}).
\]
For $u=\sqrt{48d\log m}$ the total failure probability is at most $4m^2m^{-24}<1$ for both projections.

Pair the chosen bases $(w_a)_{a=1}^{r_k}$ of $R_k$ and $(w'_a)_{a=1}^{r_k}$ of $S_{k+1}$ in any order. For independent symmetric signs $\varepsilon_a$, define
\[
 U_kw_a:=\varepsilon_a w'_a,\quad
 V_k=U_kP_k=\sum_{a=1}^{r_k}\varepsilon_a w'_a w_a^* .
\]
Each entry of $\sqrt{m_km_{k+1}}\,V_k$ is a sum of $r_k$ independent signs. By the same tail estimate and the union bound over the $m_km_{k+1}$ entries, the probability that \eqref{eq:cross-max} fails is at most $2(m_km_{k+1})^{-23}<1$. We fix such signs for each $k$. The two projection identities follow from the choice of $U_k$.
\end{proof}

We now form a square-zero matrix on the sum of the layers. Let
\[
 I=\bigsqcup_{k\geq1}G_k,\quad
 \mathcal H=\ell_2(I;\K)
      =\left(\bigoplus_{k\geq1}\ell_2(G_k;\K)\right)_2.
\]
The subspaces $R_k\oplus S_{k+1}$ are mutually orthogonal in $\mathcal H$. On each such subspace define
\begin{equation}\label{eq:K-on-pair}
 \mathcal K(x,y)=\frac{1}{r_k}\bigl(z,-U_kz\bigr),
 \quad z=x+U_k^*y,
 \quad x\in R_k,\ y\in S_{k+1},
\end{equation}
and let $\mathcal K$ vanish on the orthogonal complement of the sum of these subspaces.

Put $D_1:=0$ and $D_k:=Q_k/r_{k-1}$ for $k\ge2$.
\begin{lemma}\label{lem:nilpotent}
The operator $\mathcal K:\mathcal H\to\mathcal H$ is bounded and satisfies $\mathcal K^2=0$. Its only possibly nonzero coordinate blocks are
\begin{equation}\label{eq:K-blocks}
\begin{split}
 \mathcal K_{G_k,G_k}
   =&\frac{P_k}{r_k}
       -D_k,\\
 \mathcal K_{G_{k+1},G_k}=&-\frac{V_k}{r_k},\\
 \mathcal K_{G_k,G_{k+1}}=&\frac{V_k^*}{r_k}.
\end{split}
\end{equation}
The coordinate diagonal satisfies
\begin{equation}\label{eq:K-diagonal}
 \mathcal K_{ii}=\begin{cases}
            \frac{1}{m_1},&i\in G_1,\\
            0,&i\in G_k,\ k\geq2.
         \end{cases}
\end{equation}
\end{lemma}

\begin{proof}
Identifying $S_{k+1}$ with $R_k$ by $U_k$, we obtain from \eqref{eq:K-on-pair} the matrix
\[
 \frac{1}{r_k}\begin{pmatrix}I&I\\-I&-I\end{pmatrix}
\]
on the $k$th orthogonal summand. Its square is zero and its nonzero singular values are $2/r_k$ with multiplicity $r_k$. This proves boundedness and nilpotence. On $G_k$ the $P_k$ component of $v$ contributes $(P_kv,-V_kv)/r_k$ on $G_k\sqcup G_{k+1}$, while for $k\ge2$ the $Q_k$ component contributes $(V_{k-1}^*v,-Q_kv)/r_{k-1}$ on $G_{k-1}\sqcup G_k$. The remaining component is annihilated. This proves \eqref{eq:K-blocks}. By \eqref{eq:ranks} and \eqref{eq:flat-projection}, the diagonal of $P_k/r_k$ equals $1/m_k$, as does that of $D_k$ for $k\ge2$, proving \eqref{eq:K-diagonal}.
\end{proof}

For arbitrary layer masses $b_k>0$, set $\nu_k=b_k/m_k$ and $\mu_s=\nu_k$ for $s\in G_k$. Define
\begin{equation}\label{eq:definition-a}
 a_{ij}=\frac{\mathcal K_{ij}}{\sqrt{\mu_i\mu_j}}
 \quad(i,j\in I).
\end{equation}
Each row and column meets at most three layers. Hence all products below are finite sums, and by Lemma~\ref{lem:nilpotent} we have
\begin{equation}\label{eq:weighted-zero}
 \sum_{l\in I}\mu_l a_{il}a_{lj}
 =\frac{1}{\sqrt{\mu_i\mu_j}}
      \sum_{l\in I}\mathcal K_{il}\mathcal K_{lj}=0
 \quad(i,j\in I).
\end{equation}
By \eqref{eq:K-diagonal}, we also have
\begin{equation}\label{eq:weighted-trace}
 \sum_{i\in I}\mu_i a_{ii}
 =\sum_{i\in I}\mathcal K_{ii}
 =m_1\frac{1}{m_1}=1.
\end{equation}
The sum in \eqref{eq:weighted-trace} is a coordinate diagonal sum. Indeed, $\mathcal K$ is not trace class since its singular values sum to $\sum_k r_k(2/r_k)=\infty$.

For $u\in R_k$ let $J_k u$ have value $u$ on $G_k$, value $-c_k U_k u$ on $G_{k+1}$, and zero on the other layers, where $c_k=\sqrt{\nu_k/\nu_{k+1}}$. We denote the algebraic sum by $\mathcal A$ and define $L_k$ on it by
\[
 \mathcal A:=\sum_k J_kR_k,\quad L_k y:=P_k(y|_{G_k})\quad(y\in\mathcal A).
\]
We omit terms of index zero.

\begin{proposition}\label{prop:link-columns}
Let $x_s=(a_{is})_{i\in I}$ and let $C_k:\K^{G_k}\to\K^{(I)}$ send $e_s$ to $x_s$. Here $\K^{(I)}$ is the space of finitely supported families on $I$. Then
\begin{equation}\label{eq:common-column}
 C_kv=\frac{J_kP_kv}{\nu_k r_k}
       +\frac{J_{k-1}U_{k-1}^*Q_kv}
                   {r_{k-1}\sqrt{\nu_{k-1}\nu_k}} .
\end{equation}
In particular,
\[
 \operatorname{span}\{x_s:s\in I\}=\mathcal A .
\]
Let $D^{(k)}:=r_k^{-1}J_kL_k$ and $D^{(0)}=0$. On $\mathcal A$ one has
\begin{equation}\label{eq:link-difference}
 \nu_k\sum_{s\in G_k} y(s)x_s=(D^{(k)}-D^{(k-1)})y .
\end{equation}
\end{proposition}
\begin{proof}
By \eqref{eq:K-blocks} and \eqref{eq:definition-a}, the contributions of $P_kv$ and $Q_kv$ on $G_k$ are $P_kv/(\nu_k r_k)$ and $-D_kv/\nu_k$, respectively. The first extends to $G_{k+1}$ by $-c_kU_k$. For $k\ge2$ the second is the $G_k$ component of the link starting at $U_{k-1}^*Q_kv/(r_{k-1}\sqrt{\nu_{k-1}\nu_k})$ on $G_{k-1}$, since $c_{k-1}=\sqrt{\nu_{k-1}/\nu_k}$. This proves \eqref{eq:common-column} and $\ran C_k\subset\mathcal A$. Conversely, $J_kv=\nu_k r_k C_kv$ for $v\in R_k$.

Orthogonality of $R_k$ and $S_k$ implies $L_kJ_j=0$ for $j\ne k$ and $L_kJ_k=I_{R_k}$. Consequently,
\[
 y|_{G_k}=L_ky-c_{k-1}U_{k-1}L_{k-1}y,\quad y\in\mathcal A .
\]
Substituting into \eqref{eq:common-column}, we obtain \eqref{eq:link-difference} since $\nu_k c_{k-1}=\sqrt{\nu_{k-1}\nu_k}$ for $k\ge2$.
\end{proof}

In Section~\ref{sec:no-cap} the masses are summable and we sum \eqref{eq:link-difference} over the layers. For the nonsummable masses in Subsection~\ref{sec:links}, the individual differences control traces of compressions.

\subsection{Layer norms, column estimates and signed sums}\label{sec:common-estimates}

For either choice of masses put $\Pi_k=I-P_k-Q_k$ and define a Hilbert norm on $\K^{m_k}=\K^{G_k}$ by
\begin{equation}\label{eq:Hk}
 H_k(z)^2=\frac{r_k}{m_k}\|P_kz\|_2^2
  +\mathbf 1_{\{k\geq2\}}\frac{r_{k-1}}{m_k}\|Q_kz\|_2^2
  +\|\Pi_kz\|_2^2.
\end{equation}

\begin{lemma}\label{lem:interpolation}
For every $k$ one has
\begin{equation}\label{eq:B-H}
 \|z\|_\infty\leq\sqrt3\,H_k(z)\quad(z\in\K^{m_k}).
\end{equation}
For $t>0$ and $0<\theta<1$ let
\begin{equation}\label{eq:J-definition}
 K_k(t,z)=\inf_{a+b=z}
              \bigl(H_k(a)^2+t^2\|b\|_\infty^2\bigr)^{\frac{1}{2}}
\end{equation}
and
\begin{equation}\label{eq:N-definition}
 N_{k,\theta}(z)^2
 =2\theta(1-\theta)\int_0^\infty
       K_k(t,z)^2t^{-2\theta}\,\frac{dt}{t}.
\end{equation}
Then $N_{k,\theta}$ is a norm, and
\begin{equation}\label{eq:two-sided-N}
 \frac{\|z\|_\infty}{\sqrt6}
 \leq N_{k,\theta}(z)
 \leq H_k(z)^{1-\theta}\|z\|_\infty^\theta
 \quad(z\in\K^{m_k},\ 0<\theta<1).
\end{equation}
\end{lemma}

\begin{proof}
For $P=P_k,Q_k,\Pi_k$ write $\lambda_P$ for the coefficient of $\|Pz\|_2^2$ in \eqref{eq:Hk}, omitting zero projections. By \eqref{eq:flat-projection}, $\|Pe_i\|_2^2=\lambda_P$ for the first two projections and $\|\Pi_ke_i\|_2^2\le1$. Thus
\[
 |z(i)|=\biggl|\sum_P\langle Pz,Pe_i\rangle\biggr|
 \le H_k(z)\biggl(\sum_P\frac{\|Pe_i\|_2^2}{\lambda_P}\biggr)^{\frac{1}{2}}
 \le\sqrt3\,H_k(z).
\]
By \eqref{eq:B-H}, Lemma~\ref{layer-local} applies and proves the norm assertion and \eqref{eq:two-sided-N}.
\end{proof}

Each column of \eqref{eq:definition-a} is supported on at most three consecutive layers. We estimate its norm on each of them.

\begin{lemma}\label{lem:columns}
For layers as in Lemma~\ref{lem:random}, equip the $k$th layer with the interpolation norm $N_{k,\theta_k}$ obtained from \eqref{eq:Hk} and the supremum norm, with $0<\theta_k<1$. Suppose adjacent masses satisfy $M^{-1}\le b_{k+1}/b_k\le M$. If $s\in G_l$ and $k\ge2$, then
\begin{equation}\label{eq:common-column-estimate}
 N_{k,\theta_k}(x_s|_{G_k})
 \le C_M b_k^{-1}\left(\frac{\log(m_km_{k+1})}{r_{k-1}}\right)^{\frac{\theta_k}{2}}.
\end{equation}
\end{lemma}
\begin{proof}
Let $z:=x_s|_{G_k}$. Only $|k-l|\le1$ can contribute. For $k=l\ge2$, we obtain from \eqref{eq:common-column}
\[
 z=\frac{m_k}{b_k}\left(\frac{P_k}{r_k}-\frac{Q_k}{r_{k-1}}\right)e_s .
\]
For either projection $P$ of rank $d$ in this formula, the column $Pe_s$ has Euclidean length $\sqrt{d/m_k}$, and $H_k$ multiplies this length by $\sqrt{d/m_k}$. Thus each normalized contribution has $H_k$-norm $b_k^{-1}$. The two terms are $H_k$-orthogonal and have identical diagonal coordinates at $s$. By \eqref{eq:flat-projection}, we therefore have
\[
 H_k(z)=\sqrt2\,b_k^{-1},\quad
 \|z\|_\infty\le Cb_k^{-1}\sqrt{\frac{\log m_k}{r_{k-1}}} .
\]
For $|k-l|=1$ put $d=r_{\min(k,l)}$. Up to sign, the unscaled column is $V_l e_s$ if $k=l+1$ and $V_k^*e_s$ if $k=l-1$. In either case its squared Euclidean length is $d/m_l$, the diagonal of the initial projection on the source layer. The scalar factor has modulus $\sqrt{m_km_l}/(d\sqrt{b_k b_l})$, and the Euclidean weight of its range in $H_k$ is $\sqrt{d/m_k}$. Consequently
\[
 H_k(z)=\frac{1}{\sqrt{b_k b_l}},\quad
 \|z\|_\infty\le\frac{C}{\sqrt{b_k b_l}}\,
             \sqrt{\frac{\log(m_km_l)}{d}},
\]
by \eqref{eq:cross-max}. Since $d\ge r_{k-1}$, $m_l\le m_{k+1}$ and $M^{-1}\le b_l/b_k\le M$, we interpolate using \eqref{eq:two-sided-N} to obtain \eqref{eq:common-column-estimate} in both cases.
\end{proof}

For the estimates on the closed link span we record a second consequence of interpolation. It will also be used for the nonsummable masses in Subsection~\ref{sec:links}.

\begin{lemma}\label{lem:link-moment}
Use the Walsh layers of Lemma~\ref{lem:random}, comparable adjacent masses as in Lemma~\ref{lem:columns}, and endpoint norms \eqref{eq:Hk} and $\|\cdot\|_\infty$. Denote the interpolated layer norms by $N_j$ and let $\|\cdot\|_0$ denote the norm of the corresponding $\ell_2$-sum. Thus
\[
 N_j:=N_{j,\theta_j},\quad
 \|y\|_0^2:=\sum_j N_j(y|_{G_j})^2,\quad 0<\theta_j<1 .
\]
Let
\[
 M_k=\log(2m_{k+1}),\quad \omega_k=r_k^{\frac{\theta_{k+1}}{2}}.
\]
Suppose eventually $\theta_{k+1}\le\theta_k$, $M_k\le r_k$ and $\sup_k M_k^{\theta_{k+1}}<\infty$. On the closure of $\mathcal A$ in this norm we have
\[
 \|L_k:\overline{\mathcal A}\to(R_k,\|\cdot\|_2)\|\le C\omega_k .
\]
If $\varepsilon$ is a vector of independent symmetric signs on $G_k$ and $\zeta=P_k\varepsilon$, then on $R_k$
\begin{equation}\label{eq:link-moment}
   \mathbb E\,\zeta\zeta^*=I_{R_k},\quad
   \mathbb E\|J_k\zeta\|_0^2\le C \frac{r_k}{\omega_k^2} .
\end{equation}
Here $C$ depends on the comparison of adjacent masses and the displayed parameter bounds. We enlarge it if necessary to cover the finitely many initial layers.
\end{lemma}
\begin{proof}
On layer $j\ge2$ put $p_j(z)=\sqrt{r_{j-1}/m_j}\|Q_jz\|_2$. Then $p_j(z)\le H_j(z)$ and $p_j(z)\le\sqrt{r_{j-1}}\|z\|_\infty$. In \eqref{eq:J-definition}, applying Cauchy--Schwarz to $p_j(z)\le H_j(a)+\sqrt{r_{j-1}}\|b\|_\infty$ for $a+b=z$ and taking the infimum, we obtain
\[
 K_j(t,z)\ge\frac{p_j(z)}{\sqrt{1+\frac{r_{j-1}}{t^2}}}
 \ge\frac{p_j(z)}{\sqrt2}\min\biggl(1,\frac{t}{\sqrt{r_{j-1}}}\biggr).
\]
By \eqref{eq:layer-min-integral} we obtain
\begin{equation}\label{eq:link-Q-bound}
 p_j(z)\le\sqrt2\,r_{j-1}^{\frac{\theta_j}{2}}N_j(z).
\end{equation}
For $y\in\mathcal A$ the relation $Q_{k+1}(y|_{G_{k+1}})=-c_kU_k L_ky$ yields
\[
 p_{k+1}(y|_{G_{k+1}})^2
   =\frac{b_k r_k}{b_{k+1}m_k}\|L_ky\|_2^2 .
\]
Using \eqref{eq:link-Q-bound}, $m_k=2r_k$ and the mass comparison, we deduce
\[
 \|L_ky\|_2\le 2\sqrt{\frac{b_{k+1}}{b_k}}\,\omega_k N_{k+1}(y|_{G_{k+1}})
 \le C\omega_k\|y\|_0 .
\]
This estimate extends $L_k$ continuously to $\overline{\mathcal A}$ and the extension is still $P_k(y|_{G_k})$, since the $k$th layer is finite dimensional.

By independence, $\mathbb E(\zeta\zeta^*)=P_k$, which restricts to the identity on $R_k$. Let
\[
 A^{(k)}:=P_k,\quad A^{(k+1)}:=-c_kV_k,\quad
 z_j:=A^{(j)}\varepsilon\quad(j=k,k+1).
\]
These are the two layers of $J_k\zeta$. Using $\|\varepsilon\|_2^2=m_k$ and \eqref{eq:Hk}, we obtain
\[
 H_k(z_k)^2\le r_k,\quad
 H_{k+1}(z_{k+1})^2
 \le \frac{r_k}{m_{k+1}}c_k^2m_k
 =\frac{b_k}{b_{k+1}}r_k .
\]
By \eqref{eq:flat-projection} and $V_k V_k^*=Q_{k+1}$, the squared row lengths are
\[
 (A^{(j)}(A^{(j)})^*)_{ii}=
 \begin{cases}
 \frac{r_k}{m_k}, &j=k,\\
 c_k^2 \frac{r_k}{m_{k+1}}=(\frac{b_k}{b_{k+1}})\frac{r_k}{m_k}, &j=k+1 .
 \end{cases}
\]
Thus we may apply \eqref{eq:layer-sign-maximum} to the columns of $A^{(j)}$ with $b^2=\max_i\sum_s|A^{(j)}_{is}|^2\le C$. Since $m_j\le m_{k+1}$, we obtain $\mathbb E\|z_j\|_\infty^2\le C M_k$. By \eqref{eq:two-sided-N} and concavity of $s^{\theta_j}$,
\begin{align*}
 \mathbb E N_j(z_j)^2
 \le&\ (Cr_k)^{1-\theta_j}\bigl(\mathbb E\|z_j\|_\infty^2\bigr)^{\theta_j}\\
 \le&\ Cr_k(\frac{M_k}{r_k})^{\theta_j}
 \le Cr_k \frac{M_k^{\theta_{k+1}}}{\omega_k^2} .
\end{align*}
For the last inequality we used $M_k/r_k\le1$ and $\theta_j\ge\theta_{k+1}$, valid for large $k$. Summing over $j=k,k+1$, using $\sup_k M_k^{\theta_{k+1}}<\infty$ and increasing $C$ for finitely many initial layers proves \eqref{eq:link-moment}.
\end{proof}

\section{Subspaces without the compact approximation property}\label{sec:no-cap}

We first prove a more general form of Theorem~\ref{thm:main}. In the notation of Section~\ref{sec:common} we take $Y$ to be the $\ell_2$-sum of the layers and $F$ to be the closed span of the links. The integral in \eqref{eq:intro-profile} will allow us to choose summable masses $b_k$ with uniformly bounded columns $x_s$. Then the sum of the trace differences defines a continuous functional on $\mathcal L(F)$ for the topology of uniform convergence on compact sets.

\begin{theorem}\label{thm:profiles}
Let $D:[1,\infty)\to(0,\infty)$ be nondecreasing and tend to infinity. Suppose that $D$ is continuously differentiable on a tail and satisfies \eqref{eq:intro-profile}. There is a separable reflexive space $Y$ of type $2$ with MAP and a $1$-unconditional FDD, and a closed subspace $F\subset Y$, such that both $F$ and $F^*$ fail CAP. For each $S\in\{F,Y,F^*,Y^*\}$,
\[
 d_n(S)\asymp_D\Delta_n(S)\asymp_D D(L(n))\quad(n\ge1).
\]
\end{theorem}

\subsection{Summable masses and the ambient space}

For $k\ge1$ put
\[
 t_k:=k+3,\quad \psi(t):=\frac{t}{\log t}\quad(t\ge4),\quad
 h_k:=\lceil\exp(\psi(t_k))\rceil .
\]
In the construction of Subsection~\ref{sec:common-walsh} take
\begin{equation}\label{eq:parameters}
 r_0=0,\quad r_k=2^{h_k},\quad
 m_k=2r_k=2^{1+h_k}\quad(k\geq1).
\end{equation}

The integers $h_k$ increase strictly. On $[4,e^2]$ both factors of $e^{\psi(t)}\psi'(t)$ are nondecreasing and their product exceeds one at $4$. For $t\ge e^2$ we have $t>(\log t)^2$, so $e^{\psi(t)}>t$ and $e^{\psi(t)}\psi'(t)>t/(2\log t)>1$.

Take $D$ as in Theorem~\ref{thm:profiles}. We choose $k_0$ so large that $D(\psi(t_{k_0}))>1$ and the derivative bound in \eqref{eq:intro-profile} holds for $u\ge\psi(t_{k_0})$. Let
\begin{equation}\label{eq:profile-weights}
 w_k=D(\psi(t_k))\quad(k\ge k_0),\quad
 w_k=w_{k_0}\quad(k<k_0).
\end{equation}
For $u=\psi(t)$ we have $dt/du=(\log t)^2/(\log t-1)\sim\log u$. Since $1/D(\psi(t))$ is nonincreasing, it follows from the integral test that
\[
 \sum_k \frac{1}{w_k}<\infty
 \quad\Longleftrightarrow\quad
 \int^\infty\frac{\log u}{D(u)}\,du<\infty .
\]
In particular, summability for this choice of ranks and weights requires $u\log u=o(D(u))$, since
\[
 \frac{u\log(\frac{u}{2})}{2D(u)}
 \le\int_{\frac{u}{2}}^{u}\frac{\log v}{D(v)}\,dv\to0 .
\]
Set $b_k=c/w_k$, where $c=(\sum_k w_k^{-1})^{-1}$, and $\mu_s=b_k/m_k$ for $s\in G_k$. Thus $\sum_{s\in I}\mu_s=1$. We integrate the bound on $D'/D$ in \eqref{eq:intro-profile} to obtain
\begin{equation}\label{eq:profile-comparison}
 1\le\frac{D(v)}{D(u)}\le (\frac{v}{u})^B
 \quad(v\ge u\ge\psi(t_{k_0})).
\end{equation}
Since $\psi(t_{k+1})/\psi(t_k)\to1$, we have $w_{k+1}/w_k\to1$, so adjacent masses are comparable. The constants in this section may depend on $D$.

Use the projections, isometries and columns of Subsection~\ref{sec:common-walsh} for these ranks and masses. For the norms in \eqref{eq:N-definition} take $\theta_1=1/2$ and
\begin{equation}\label{eq:theta}
 \theta_k=\min\left\{\frac{1}{2},\frac{2\log w_k}{\log r_{k-1}}\right\}\quad(k\ge2).
\end{equation}
Let $E_k:=(\K^{m_k},N_{k,\theta_k})$ for $k\ge1$ and define
\begin{equation}\label{eq:space-X}
 Y=\left(\bigoplus_{k\geq1}E_k\right)_2,
 \quad
 \|x\|_Y^2=\sum_{k\geq1}N_{k,\theta_k}(x|_{G_k})^2.
\end{equation}
The blocks are finite dimensional. Thus $Y$ is separable, and we have the canonical identifications
\begin{equation}\label{eq:layer-sum-dual}
 Y^*=\left(\bigoplus_k E_k^*\right)_2,\quad
 Y^{**}=\left(\bigoplus_k E_k^{**}\right)_2=Y.
\end{equation}
Thus $Y$ is reflexive. The blocks form a $1$-unconditional FDD, and the partial sum projections are contractions. Hence the space has MAP. For $\delta_s(x)=x(s)$ we have by \eqref{eq:two-sided-N}
\begin{equation}\label{eq:coordinate-functional}
 \sup_{s\in I}\|\delta_s\|_{Y^*}\leq\sqrt6.
\end{equation}

The choice of $\psi$ also controls the cost of passing from $r_{k-1}$ to $m_k$ in the local comparison. The increment $\psi(t_k)-\psi(t_{k-1})$ is of order $1/\log t_k$, which compensates for the growth of $\log w_k$. We record the estimates for general weights.
\begin{proposition}\label{prop:balance}
Fix the ranks in \eqref{eq:parameters}, put $A_k=\log(m_km_{k+1})$ and write $j(n)=\min\{j:n\le m_j\}$. Suppose that $v_k>1$ is nondecreasing, $\log v_k=O(\log t_k)$, and
\[
 \log\log v_{k+1}-\log\log v_k=o(\frac{1}{\log t_k}).
\]
Define $\tau_1=1/2$ and $\tau_k=\min\{1/2,2\log v_k/\log r_{k-1}\}$ for $k\ge2$. Then
\[
 \sup_{k\ge2}v_k(\frac{A_k}{r_{k-1}})^{\frac{\tau_k}{2}}<\infty,\quad
 \sup_k\min(n,m_k)^{\frac{\tau_k}{2}}\le C_v v_{j(n)} .
\]
Moreover $A_k^{\tau_k/2}\to1$, and for all sufficiently large $k$, $\tau_{k+1}\le\tau_k$ and $r_{k-1}^{\tau_k/2}=v_k$. For $v_k=w_k$ from \eqref{eq:profile-weights}, we have $\tau_k=\theta_k$ by \eqref{eq:theta} and $w_k\asymp_D D(L(n))$ on both $m_{k-1}<n\le m_k$ and $r_{k-1}<n\le r_k$ for $k\ge2$. In particular the second bound is at most $C_D D(L(n))$ for every $n$.
\end{proposition}
\begin{proof}
Let $t:=t_k$. The mean value theorem and $\log h_k=\psi(t)+O(e^{-\psi(t)})$ yield
\[
 \log(\frac{h_k}{h_{k-1}})=\frac{(1+o(1))}{\log t},\quad
 \frac{(1+h_k)}{h_{k-1}}=1+O(\frac{1}{\log t}).
\]
Since $\log v_k=O(\log t)$, we eventually have
\[
 \tau_k=\frac{2\log v_k}{h_{k-1}\log 2}
        =O(e^{-\psi(t-1)}\log t),\quad r_{k-1}^{\frac{\tau_k}{2}}=v_k .
\]
For those indices,
\[
 \log\frac{\tau_{k+1}}{\tau_k}
 =\log\log v_{k+1}-\log\log v_k-\log\frac{h_k}{h_{k-1}}
 =-\frac{1+o(1)}{\log t}<0.
\]
Since $\log A_k=O(\psi(t))$, we have $\tau_k\log A_k\to0$. Hence $v_k(A_k/r_{k-1})^{\tau_k/2}=A_k^{\tau_k/2}\to1$, proving the first bound.

For $k\ge2$ one has
\[
 m_k^{\frac{\tau_k}{2}}\le v_k^{\frac{(1+h_k)}{h_{k-1}}}\le C_v v_k.
\]
The last inequality uses $\log v_k=O(\log t)$. For $j=j(n)$ and $k\le j$ use $v_k\le v_j$, increasing $C_v$ to cover $k=1$. For $k>j$ and large $j$, $n^{\tau_k/2}\le m_j^{\tau_j/2}$ by monotonicity. For the remaining values of $j$, $n$ is bounded and $\tau_k\le1/2$ suffices.

For the weights in \eqref{eq:profile-weights}, \eqref{eq:profile-comparison} implies $\log w_k=O_D(\log t_k)$. For large $t$, we differentiate to obtain
\[
 0\le \frac{d}{dt}\log\log D(\psi(t))
 \le\frac{B\psi'(t)}{\psi(t)\log D(\psi(t))}=O_D(\frac{1}{t}).
\]
This proves the required bound on the differences of $\log\log w_k$. Finally $L(r_k)=1+\log(h_k\log2)+o(1)=\psi(t_k)+O(1)$, and likewise for $L(m_k)$. Since $\psi(t_{k-1})/\psi(t_k)\to1$, it follows by monotonicity that $L(n)/\psi(t_k)\to1$ uniformly on both intervals. By \eqref{eq:profile-comparison}, $D(L(n))/w_k\to1$ uniformly there as well. Adjusting constants covers the initial indices.
\end{proof}

\begin{proposition}\label{prop:global-distance}
For the space $Y$ in \eqref{eq:space-X} with weights \eqref{eq:profile-weights},
\begin{equation}\label{eq:global-distance}
 6^{-\frac{1}{2}}B_n\le d_n(Y)\le B_n\le C_D D(L(n))
 \quad(n\geq1),\quad B_n=\sup_k\min(n,m_k)^{\frac{\theta_k}{2}}.
\end{equation}
In particular $d_n(Y)=o((\log n)^\varepsilon)$ for every $\varepsilon>0$.
\end{proposition}

\begin{proof}
Let $E\subset Y$ have dimension $n$. Write $\pi_k$ for the projection onto $E_k$ and $F_k=\pi_k(E)$. If $q_k=\dim F_k>0$, then $q_k\le\min(n,m_k)$ and by Lemma~\ref{layer-local},
\begin{equation}\label{eq:block-BM}
 d(F_k,\ell_2^{q_k})\le q_k^{\frac{\theta_k}{2}}\le B_n .
\end{equation}
By \eqref{eq:block-BM} we may choose a Hilbert norm on $F_k$ with
\begin{equation}\label{eq:euclidean-block}
 N_{k,\theta_k}(z)\leq|z|_k
 \leq q_k^{\frac{\theta_k}{2}}N_{k,\theta_k}(z)
 \quad(z\in F_k).
\end{equation}
As $B_n\le n^{1/4}$, we sum the squares in \eqref{eq:euclidean-block} over the nonzero blocks to obtain a Hilbert norm on $E$ with
\begin{equation}\label{eq:E-distance}
 \|x\|_Y\le |x|_E:=\biggl(\sum_k|\pi_kx|_k^2\biggr)^{\frac{1}{2}}\le B_n\|x\|_Y .
\end{equation}
Taking the supremum over $E$ in \eqref{eq:E-distance}, we obtain $d_n(Y)\le B_n$.

For the reverse estimate fix a layer $k$ and put $q=\min(n,m_k)$. Its first $q$ coordinate vectors satisfy $N_{k,\theta_k}(e_j)\ge1/\sqrt6$. Every sign combination of these vectors has supremum norm one and $H_k$-norm at most $\sqrt q$, since $H_k\le\|\cdot\|_2$. Its interpolation norm is therefore at most $q^{(1-\theta_k)/2}$. If $N_{k,\theta_k}\le h\le K N_{k,\theta_k}$ is a Hilbert comparison on their span, we average over independent symmetric signs to obtain
\[
 \frac{q}{6}\le\sum_{j=1}^q h(e_j)^2
   =\mathbb E\,h\left(\sum_{j=1}^q\varepsilon_je_j\right)^2
    \le K^2 q^{1-\theta_k}.
\]
Thus $K\ge q^{\theta_k/2}/\sqrt6$. Extending the coordinate span to dimension $n$ and taking the supremum in $k$ proves the lower bound. The last inequality in \eqref{eq:global-distance} follows from Proposition~\ref{prop:balance}. By \eqref{eq:profile-comparison}, $D(L(n))=O_D(L(n)^B)$, proving the final assertion.
\end{proof}

\subsection{Uniform column estimates and distortion on the links}

Since adjacent masses are comparable, we combine Lemma~\ref{lem:columns} and Proposition~\ref{prop:balance} to obtain, for $k\ge2$ and $s\in I$,
\[
 N_{k,\theta_k}(x_s|_{G_k})
 \le\frac{C_M}{c}\, w_k\left(\frac{A_k}{r_{k-1}}\right)^{\frac{\theta_k}{2}}
 \le C_D .
\]
The first layer meets only columns with $s\in G_1\sqcup G_2$, and each column occupies at most three layers. Therefore
\begin{equation}\label{eq:uniform-columns}
 M_0:=\sup_{s\in I}\|x_s\|_Y<\infty.
\end{equation}

Set $F=\overline{\mathcal A}^{\,Y}$. To obtain the lower bound on $F$ we shall compare the lengths of the vectors $J_kP_ke_s$ with the mean square norm of their signed sum.

\begin{proposition}\label{prop:exact-link-distance}
For the parameters of \eqref{eq:parameters} and \eqref{eq:profile-weights}, there are constants $c_D,C_D>0$ such that
\[
 c_D D(L(n))\le d_n(F)\le d_n(Y)\le C_D D(L(n))
 \quad(n\ge1).
\]
\end{proposition}
\begin{proof}
The upper bound follows from Proposition~\ref{prop:global-distance} and $F\subset Y$. For the lower bound we first compare the norm on $J_kR_k$ with an arbitrary Hilbert norm. The estimates at dimensions $r_k$ will then give the bound in every dimension.

By Proposition~\ref{prop:balance}, eventually $\theta_{k+1}\le\theta_k$ and $\omega_k=w_{k+1}$. To verify the other hypotheses of Lemma~\ref{lem:link-moment}, we use \eqref{eq:parameters} to obtain
\[
 M_k=(2+h_{k+1})\log2=O(h_k)=o(r_k),\quad
 M_k^{\theta_{k+1}}\le A_{k+1}^{\theta_{k+1}}\to1.
\]
Adjacent masses are comparable by \eqref{eq:profile-comparison}. Thus Lemma~\ref{lem:link-moment} applies to $F$. For $s\in G_k$ let $y_s=J_kP_ke_s$. These vectors span the $r_k$-dimensional subspace $J_kR_k$. By \eqref{eq:flat-projection}, $y_s(s)=(P_k)_{ss}=r_k/m_k=1/2$, so $\|y_s\|_Y\ge1/(2\sqrt6)$ by \eqref{eq:two-sided-N}. For a Hilbert comparison $\|\cdot\|_Y\le h\le K\|\cdot\|_Y$ on $J_kR_k$,
\[
 \frac{m_k}{24}\le\sum_{s\in G_k}h(y_s)^2
 =\mathbb E\,h(J_kP_k\varepsilon)^2
  \le K^2 C \frac{r_k}{\omega_k^2} .
\]
Here the signs are orthogonal in $L_2$, and \eqref{eq:link-moment} applies with $\|\cdot\|_0=\|\cdot\|_Y$. Since $m_k=2r_k$, we obtain $d_{r_k}(F)\ge c_D\omega_k$. Thus for $r_{k-1}<n\le r_k$ and large $k$, it follows from Proposition~\ref{prop:balance} that
\[
 d_n(F)\ge d_{r_{k-1}}(F)\ge c_D\omega_{k-1}
          =c_D w_k\ge c'_D D(L(n)).
\]
Adjusting the constant covers the remaining dimensions.
\end{proof}

For fixed $n$ the tails $Y_{\ge K}=(\bigoplus_{k\ge K}E_k)_2$ satisfy
\[
 1\le d_n(F\cap Y_{\ge K})\le d_n(Y_{\ge K})
 \le n^{\sup_{k\ge K}\frac{\theta_k}{2}}\to1
\]
by \eqref{eq:euclidean-block} and the proof of Proposition~\ref{prop:balance}. Indeed $F\cap Y_{\ge K}$ has finite codimension in $F$. More precisely, $B_0=\sup_k k\theta_k<\infty$ by the same proof, so for each $\eta>0$ any positive integer $K\ge B_0\log n/(2\log(1+\eta))$ suffices for distortion at most $1+\eta$.

\subsection{Failure of compact approximation}

The same estimate for signed sums controls the normalized traces on the links. These traces are partial sums of the functional below.

\begin{proposition}\label{prop:no-cap}
In the setting of Lemma~\ref{lem:link-moment}, suppose the layer masses have finite sum and the columns $x_s$ are uniformly bounded in the $\ell_2$-sum of the layers. On the closed link span $F$ the functional
\[
  \Lambda(S)=\sum_{s\in I}\mu_s\,\delta_s(Sx_s),
                    \quad S\in\mathcal L(F),
\]
is continuous for uniform convergence on compact subsets of $F$. It satisfies $\Lambda(I_F)=1$ and vanishes on every compact operator on $F$. Both $F$ and $F^*$ fail the compact approximation property.
\end{proposition}
\begin{proof}
\emph{The separating functional.} Put $f_s=\delta_s|_F$. By Proposition~\ref{prop:link-columns} and \eqref{eq:two-sided-N}, $x_s\in F$ and $\|f_s\|\le\sqrt6$, so the series converges absolutely. Choose increasing finite sets $I_j$ exhausting $I$ with $\sum_{s\notin I_j}\mu_s\le2^{-j}$. Then
\[
 a_s:=1+\sum_{j\ge1}\mathbf 1_{\{s\notin I_j\}}\to\infty
 \quad\text{off finite sets},\quad
 \sum_s a_s\mu_s\le\sum_k b_k+1.
\]
Hence $\mathcal C:=\{0\}\cup\{x_s/a_s:s\in I\}$ is compact and
\[
 |\Lambda(S)|\le\sqrt6\biggl(\sum_s a_s\mu_s\biggr)\sup_{x\in\mathcal C}\|Sx\|_0 .
\]
Also $\Lambda(I_F)=1$ by \eqref{eq:weighted-trace}.

By continuity of the coordinates and boundedness of $L_j$ in Lemma~\ref{lem:link-moment}, \eqref{eq:link-difference} extends to $F$. We sum over $j\le k$ and apply $S$ to both sides to obtain
\[
 \sum_{j\le k}\sum_{s\in G_j}\mu_s f_s\otimes Sx_s
   =\frac{1}{r_k}SJ_kL_k,\quad (f\otimes x)y=f(y)x .
\]
Since $\tr(f_s\otimes Sx_s)=f_s(Sx_s)$ and $\tr(SJ_kL_k)=\tr(L_kSJ_k)$ by cyclicity, we obtain
\begin{equation}\label{eq:cap-finite-trace}
 \sum_{j\le k}\sum_{s\in G_j}\mu_s\delta_s(Sx_s)
       =\frac{1}{r_k}\tr(L_kSJ_k).
\end{equation}

\emph{Vanishing on compact operators.} Let $\alpha_k(S):=\|S|_{J_kR_k}\|$. By \eqref{eq:link-moment}, for every operator $A$ on $R_k$,
\[
 \tr A=\tr(A\,\mathbb E(\zeta\zeta^*))=\mathbb E(\zeta^* A\zeta),
 \quad\mathbb E\|\zeta\|_2^2=r_k.
\]
Applying Cauchy--Schwarz first in $R_k$ and then in the expectation, we obtain
\[
 \frac{|\tr(L_kSJ_k)|}{r_k}
 \le\frac{\|L_k\|\,\alpha_k(S)}{r_k}
       \bigl(\mathbb E\|J_k\zeta\|_0^2\bigr)^{\frac{1}{2}}
       \bigl(\mathbb E\|\zeta\|_2^2\bigr)^{\frac{1}{2}}
 \le C\alpha_k(S)
\]
by Lemma~\ref{lem:link-moment}, since the factors $\omega_k$ and $\omega_k^{-1}$ cancel.

If $S$ is compact, then $\alpha_k(S)\to0$. Indeed, extend $f\in F^*$ by Hahn--Banach to the ambient $\ell_2$-sum and write the extension as a square-summable family $(g_j)$ of layer functionals as in \eqref{eq:layer-sum-dual}. For any unit vectors $y_k\in J_kR_k$ we have
\[
 |f(y_k)|\le(\|g_k\|^2+\|g_{k+1}\|^2)^{\frac{1}{2}}\to0 ,
\]
since $y_k$ is supported on layers $k,k+1$. Thus $y_k$ is weakly null. By compactness, $\|Sy_k\|_0\to0$. Choosing $y_k$ to attain the norm of $S$ on the finite-dimensional space $J_kR_k$, we obtain $\alpha_k(S)\to0$. Passing to the limit in \eqref{eq:cap-finite-trace}, we conclude that $\Lambda(S)=0$, which rules out CAP on $F$.

\emph{Passage to the dual.} By \eqref{eq:layer-sum-dual}, the ambient $\ell_2$-sum is reflexive, and hence so is its closed subspace $F$. We identify $F^{**}$ with $F$. Since $f_s(T^*x_s)=(Tf_s)(x_s)$, we may write
\[
 \Lambda_*(T):=\Lambda(T^*)=\sum_s\mu_s(Tf_s)(x_s)
 \quad (T\in\mathcal L(F^*)).
\]
Since $\|f_s\|\le\sqrt6$, the set $\mathcal C_*:=\{0\}\cup\{f_s/a_s:s\in I\}$ is compact, and
\[
 |\Lambda_*(T)|\le\sup_s\|x_s\|_0\,\biggl(\sum_s a_s\mu_s\biggr)
                    \sup_{f\in\mathcal C_*}\|Tf\|.
\]
Thus $\Lambda_*$ is continuous for uniform convergence on compact sets. It equals one at $I_{F^*}$ and vanishes on compact operators by Schauder's theorem on adjoints of compact operators. This rules out CAP on $F^*$.
\end{proof}

\begin{proof}[Proof of Theorem~\ref{thm:profiles}]
For $Y$ in \eqref{eq:space-X} we have already verified separability, reflexivity, MAP and the $1$-unconditional FDD. By Lemma~\ref{lem:layer-type} and Proposition~\ref{prop:balance},
\[
 C_0:=\sup_k T_2(E_k)
 \le \sup_k\bigl(C\sqrt{\log(2m_k)}\bigr)^{\theta_k}<\infty,
\]
since $\log(2m_k)\le A_k$ and $A_k^{\theta_k/2}\to1$. For any finite family $(x_j)\subset Y$, we sum the squared inequalities over the blocks to obtain
\[
 \mathbb E\biggl\|\sum_j\varepsilon_j x_j\biggr\|_Y^2
 =\sum_k\mathbb E\biggl\|\sum_j\varepsilon_j\pi_k x_j\biggr\|_{E_k}^2
 \le C_0^2\sum_j\|x_j\|_Y^2 .
\]
Thus $Y$ has type $2$. We verified the hypotheses of Lemma~\ref{lem:link-moment} in the proof of Proposition~\ref{prop:exact-link-distance}. Since $\sum_k b_k=1$ and \eqref{eq:uniform-columns} holds, Proposition~\ref{prop:no-cap} shows that both $F$ and $F^*$ fail CAP.

For $S=F,Y$, Proposition~\ref{prop:exact-link-distance} shows that $d_n(S)\asymp_D D(L(n))$. If $a=2$ or $1/2$, then $L(\lfloor n^a\rfloor)=L(n)+\log a+o(1)$, so $D(L(\lfloor n^a\rfloor))/D(L(n))\to1$ by \eqref{eq:profile-comparison}. The remaining estimates follow from Corollary~\ref{cor:transfer} with $f(n)=D(L(n))$.
\end{proof}

\begin{proof}[Proof of Theorem~\ref{thm:main}]
For any $\rho>1$ and $u\ge1$ put $D(u)=u(1+\log u)^2[1+\log(1+\log u)]^\rho$. This function tends to infinity and satisfies
\[
 0\le\frac{uD'(u)}{D(u)}
 =1+\frac{2}{1+\log u}
   +\frac{\rho}{(1+\log u)[1+\log(1+\log u)]}
 \le 3+\rho .
\]
At infinity the integral in \eqref{eq:intro-profile} is comparable to
\[
 \int^\infty\frac{du}{u\log u\,(\log\log u)^\rho}.
\]
With $s=\log\log u$ this becomes $\int^\infty s^{-\rho}\,ds<\infty$. Thus Theorem~\ref{thm:profiles} applies with $D(L(n))=\Phi_\rho(n)$. For $\rho=2$ we obtain the stated estimates for $\Phi$ with absolute comparison constants.
\end{proof}

\medskip
\noindent\emph{Remark.}
The construction of Johnson and Szankowski \cite[pp.~1988--1989]{JS} takes a particularly simple form here. On $Y$ put
\[
 Tx=\sum_{s\in I}\mu_s\delta_s(x)x_s .
\]
By \eqref{eq:coordinate-functional} and \eqref{eq:uniform-columns}, $\sum_s\mu_s\|\delta_s\|\|x_s\|_Y\le\sqrt6\,M_0$. Thus $T$ is nuclear with range in $F$. For each column $x_l$ we have by \eqref{eq:weighted-zero} $\delta_i(Tx_l)=\sum_s\mu_s a_{is}a_{sl}=0$ for every $i$. Hence $T|_F=0$ by Proposition~\ref{prop:link-columns}, and $T^2=0$. Since $Y$ has MAP, the nuclear trace of $T$ is well defined \cite{Grothendieck,Trace}, and $\tr T=\sum_s\mu_s\delta_s(x_s)=1$ by \eqref{eq:weighted-trace}.

\subsection{The questions of Reinov}

Reinov \cite[\S5]{Reinov} asked whether a space without AP could satisfy logarithmic bounds on Euclidean distances and on the norms of projections onto finite-dimensional subspaces. The same space $F$ answers both questions.

\begin{corollary}\label{cor:reinov}
Let $D$ satisfy the assumptions of Theorem~\ref{thm:profiles}, and let $F\subset Y$ be the spaces constructed there. Let $W,A\in\{F,Y\}$ with $W\subseteq A$. For every $n$-dimensional $E\subset W$,
\begin{equation}\label{eq:projection-factorization}
 d(E,\ell_2^n)\le
 \inf_{\substack{P:A\to E\\ P|_E=I_E}}\gamma_2(P)
 \le C_D\,d(E,\ell_2^n).
\end{equation}
In particular,
\[
 \sup_{\substack{E\subset W\\ \dim E=n}}\;
 \inf_{\substack{P:A\to E\\ P|_E=I_E}}\gamma_2(P)
  \asymp_D d_n(W)\asymp_D D(L(n)).
\]
For $E\subset F$ we may take a projection defined on all of $Y$ with norm at most $C_D D(L(n))$.
\end{corollary}
\begin{proof}
If $P=VU$ fixes $E$ and factors through a Hilbert space, then $U|_E$ has inverse $V|_{U(E)}$ on its image. Hence $d(E,\ell_2^n)\le\|U\|\|V\|$, which proves the lower bound.

For the upper estimate choose $S:E\to\ell_2^n$ with $\|S\|\|S^{-1}\|\le2d(E,\ell_2^n)$. Since $Y$ has type $2$, we can apply Maurey's extension theorem \cite{Maurey} to obtain
\[
 \widetilde S:Y\to\ell_2^n,\quad \widetilde S|_E=S,\quad
 \|\widetilde S\|\le C_Y\|S\|.
\]
In the real case extend into $\ell_2$ and project orthogonally onto its first $n$ coordinates. In the complex case identify $(\ell_2^n)_{\mathbb R}$ with $\ell_2^{2n}(\mathbb R)$ and apply the real result to $S$ on $E_{\mathbb R}$. The type estimate is unchanged since the signs are real. The complex-linear part \eqref{eq:linear-part} of the extension still agrees with $S$ on $E$ and has no larger norm.

Now $P=S^{-1}\widetilde S|_A$ fixes $E$ pointwise and satisfies $\gamma_2(P)\le\|S^{-1}\|\|\widetilde S\|$. This proves the upper bound in \eqref{eq:projection-factorization}. Here $C_Y$ depends only on the type $2$ constant of the space $Y$ constructed for $D$. Take the supremum in $E$ and apply Theorem~\ref{thm:profiles}. For $E\subset F$ and $A=Y$ we obtain
\[
 \|P|_F\|\le\|P\|\le\gamma_2(P)\le 2C_Y d(E,\ell_2^n)\le C_D D(L(n)).\qedhere
\]
\end{proof}

\begin{remark}\label{rem:single-rate}
A single pair $F\subset Y$ suffices to improve on all the rates $\Phi_\rho$, $\rho>1$, simultaneously. Put $\lambda_1(u)=1+\log u$, $\lambda_{j+1}(u)=1+\log\lambda_j(u)$ and
\[
 D_*(u)=u\lambda_1(u)^2\lambda_2(u)\lambda_3(u)^2 .
\]
Then $0\le uD_*'(u)/D_*(u)\le6$ and
\[
 \frac{\log u}{D_*(u)}\le\frac{\lambda_3'(u)}{\lambda_3(u)^2},
 \qquad
 \frac{D_*(L(n))}{\Phi_\rho(n)}
 =\frac{\lambda_3(L(n))^2}{\lambda_2(L(n))^{\rho-1}}\longrightarrow0
 \quad(\rho>1).
\]
Thus $D_*$ satisfies \eqref{eq:intro-profile}. By Theorem~\ref{thm:profiles}, $d_n(S)=o(\Phi_\rho(n))$ for $S=F,F^*,Y,Y^*$ and every $\rho>1$. By Corollary~\ref{cor:reinov} the same estimate holds for the supremum in that corollary. For the ordinary projection norms we obtain the upper bound $C D_*(L(n))$.
\end{remark}

\section{Arbitrarily slow distortion without an FDD}\label{sec:no-fdd}

In the proof of Theorem~\ref{main} the sum of the masses $1/w_i$ diverges. The column identity still controls successive differences of normalized traces. We use a Hilbert--Schmidt estimate to show that these traces tend to zero on each finite-rank operator. To show that the traces of projections of bounded norm are uniformly close to $\{0,1\}$, we add auxiliary norms of size $W_i$. The contribution of the tail to the compressed defect has Hilbert factorization norm at most $C_K w_i^3$ for projections of norm at most $K$. This accounts for the condition $w_i^3=o(W_i)$ below.

\subsection{Normalized traces on the Walsh links}\label{sec:links}

We use the two-point argument of Read \cite[Lemma~4.9 and \S\S5--7]{Read}.

\begin{lemma}\label{lem:uniform-separation}
Let $V$ be a Banach space and let $\mathcal F$ be a nonempty family in $\mathcal L(V)$. Suppose that $\sigma_i$ are weak operator continuous linear functionals on $\mathcal L(V)$ with $\sigma_i(I_V)=1$ and that
\begin{align}
 &\sigma_i(A)\to0 &&(A\in\mathcal F),\label{axiom-finite}\\
 &\sup_{A\in\mathcal F}|\sigma_{i+1}(A)-\sigma_i(A)|
                           \to0,\label{axiom-diff}\\
 &\sup_{A\in\mathcal F}\dist(\sigma_i(A),\{0,1\})
                           \to0.\label{axiom-binary}
\end{align}
Then $\sup_{A\in\mathcal F}|\sigma_i(A)|\to0$. In particular, $I_V$ lies outside the weak operator closure of the absolutely convex hull of $\mathcal F$.
\end{lemma}

\begin{proof}
Fix $0<\eta<1/4$. Choose $m$ so that for $i\ge m$ the suprema in \eqref{axiom-diff} and \eqref{axiom-binary} are less than $1/2$ and $\eta$, respectively. For each $A\in\mathcal F$ the values $\sigma_i(A)$ then lie in the union of two disks of radius $\eta$ about $0$ and $1$. Since the distance between these disks exceeds $1/2$, successive values cannot pass from one to the other. By \eqref{axiom-finite} all values with $i\ge m$ lie in the disk about $0$. Thus $|\sigma_i|\le\eta$ on $\mathcal F$ for $i\ge m$, and hence on its weak operator closed absolutely convex hull by linearity and continuity.
\end{proof}

We take $\sigma_i$ to be the normalized trace of the compression to the $i$th Walsh link. We denote the layers by $D_i$. Summation over $D_i$ in \eqref{eq:link-difference} will compare the traces on links $i-1$ and $i$.

Let $w_i$ be nondecreasing, tend to infinity, and satisfy
\[
  2\le w_i\le 2+\log(i+2),\quad w_{i+1}\le \frac{3w_i}{2} .
\]
Let $r_0=0$ and, for $i\ge1$, let
\[
 h_i=2^{i^2+5},\quad r_i=2^{h_i},\quad m_i=2r_i,\quad
 b_i=w_i^{-1},\quad \nu_i=\frac{b_i}{m_i},\quad
 c_i=(\frac{\nu_i}{\nu_{i+1}})^{\frac{1}{2}}.
\]
Let $D_i$ be a copy of the group $\mathbb F_2^{1+h_i}$, so $|D_i|=m_i$. On $\K^{D_i}$ the Euclidean norm is taken with respect to counting measure. In this subsection $C$ denotes an absolute constant, independent of the weights and of the scalar field. Let
\[
 A_i=\log(m_i m_{i+1}),\quad \theta_1=\frac{1}{2},\quad
 \theta_i=\frac{2\log w_i}{\log r_{i-1}}\quad(i\ge2).
\]
The ranks and interpolation parameters satisfy
\begin{equation}\label{wb-parameters}
 0<\theta_{i+1}\le\theta_i\le\frac{1}{2},\quad
 r_{i-1}^{\frac{\theta_i}{2}}=w_i\quad(i\ge2),\quad
 \sup_{i\ge2} A_i^{\frac{\theta_i}{2}}\le C .
\end{equation}
Indeed, $w_2\le 2+\log 4<4$ and $\log r_1=64\log 2$. Thus $\theta_2<1/2$, and for $i\ge2$,
\[
 \frac{\theta_{i+1}}{\theta_i}
 =\frac{\log w_{i+1}}{\log w_i}\frac{h_{i-1}}{h_i}
 \le 2\cdot 2^{1-2i}<1.
\]
The middle identity in \eqref{wb-parameters} follows from the definition of $\theta_i$. Since $A_i=(2+h_i+h_{i+1})\log 2$, we have
\[
 \frac{\theta_i}{2}\log A_i\le C\frac{(i+1)^2\log(i+2)}{2^{(i-1)^2}}\quad(i\ge2),
\]
which proves the last estimate.

We apply Lemma~\ref{lem:random} with $G_i=D_i$ and the present ranks, retaining the notation for the Walsh projections and isometries. Each $s\in D_i$ has mass $\mu_s=\nu_i$.

Let $\Pi_i=I-P_i-Q_i$, where $Q_1=0$. On $D_i$ we use $H_i$ and $N_i=N_{i,\theta_i}$ from \eqref{eq:Hk} and \eqref{eq:N-definition}. By Lemmas~\ref{layer-local} and~\ref{lem:interpolation},
\begin{equation}\label{wb-local}
 \frac{\|z\|_\infty}{\sqrt6}\le N_i(z)\le H_i(z)^{1-\theta_i}\|z\|_\infty^{\theta_i},
 \quad d_p((\K^{D_i},N_i))\le p^{\frac{\theta_i}{2}}
       \quad(1\le p\le m_i).
\end{equation}

We use the maps $J_i,L_i$ and their algebraic link span $\mathcal A$ from Proposition~\ref{prop:link-columns} for these masses. For $y_i=y|_{D_i}$ we have
\[
       \|y\|_0^2=\sum_i N_i(y_i)^2,\quad L_i y=P_i y_i .
\]
The completion $X_0$ is the closure of $\mathcal A$ in the $\ell_2$-sum of the layers. By orthogonality,
\begin{equation}\label{wb-link}
 L_i J_i=I_{R_i},\quad L_i J_j=0\quad(j\ne i),\quad
 y_i=L_i y-c_{i-1}U_{i-1}L_{i-1}y .
\end{equation}
In particular, the algebraic sum is direct. Since $N_i(y_i)\le\|y\|_0$ and each layer is finite dimensional, the maps $y\mapsto y_i$ and $L_i$ are continuous. Thus \eqref{wb-link} holds on $X_0$. Here and below a term involving link zero is omitted.

We first need estimates for the columns and their images under $L_i$.

\begin{lemma}\label{lem:walsh-columns}
For $s\in D_i$ take the column $x_s=C_i e_s$ of \eqref{eq:common-column}. If $\delta_s$ denotes evaluation at $s$, then
\begin{equation}\label{wb-columns}
        \sup_s\|x_s\|_0\le C,\quad \|\delta_s\|_{X_0^*}\le\sqrt6 .
\end{equation}
For a fixed $i$, the only columns with $L_i x_s\ne0$ come from $D_i$ and $D_{i+1}$. Their Euclidean lengths on $R_i$ are, respectively, $\sqrt2\,w_i$ and $\sqrt{2w_iw_{i+1}}$.
\end{lemma}

\begin{proof}
The mass ratios satisfy $2/3\le b_{j+1}/b_j\le1$. Combining \eqref{eq:common-column-estimate} with \eqref{wb-parameters}, we obtain
\[
 N_j(x_s|_{D_j})\le C w_j\left(\frac{A_j}{r_{j-1}}\right)^{\frac{\theta_j}{2}}
 =C A_j^{\frac{\theta_j}{2}}\le C\quad(j\ge2).
\]
For the first layer, the two cases in \eqref{eq:common-column} yield
\[
 H_1(x_s|_{D_1})=
 \begin{cases}
 w_1,&s\in D_1,\\
 \sqrt{w_1w_2},&s\in D_2,\\
 0,&\text{otherwise}.
 \end{cases}
\]
Here we used $\|P_1e_s\|_2=\sqrt{r_1/m_1}$ on $D_1$ and $\|U_1^*Q_2e_s\|_2=\sqrt{r_1/m_2}$ on $D_2$. Since $w_1,w_2$ are bounded, $N_1\le\sqrt3 H_1$, and at most three layers contribute, we obtain $\|x_s\|_0\le C$. For $s\in D_i$, \eqref{wb-local} implies
\[
 |\delta_s(y)|\le\sqrt6\,N_i(y_i)\le\sqrt6\,\|y\|_0.
\]

Finally, \eqref{eq:common-column} and \eqref{wb-link} imply $L_i x_s=0$ off $D_i\cup D_{i+1}$ and
\[
 \|L_i x_s\|_2=
 \begin{cases}
 \frac{\sqrt{\frac{r_i}{m_i}}}{\nu_i r_i}=\sqrt2\,w_i,&s\in D_i,\\[6pt]
 \frac{\sqrt{\frac{r_i}{m_{i+1}}}}{r_i\sqrt{\nu_i\nu_{i+1}}}
 =\sqrt{2w_iw_{i+1}},&s\in D_{i+1}.
 \end{cases}
\]
The coefficients of the corresponding projected coordinate vector have equal modulus in the selected Walsh basis, and $U_i^*$ only changes signs and order. For each nonzero $L_i x_s$ the normalized coefficients therefore have modulus $r_i^{-1/2}$.
\end{proof}

We next compare the layer norms with Hilbert norms, using the fact that each link occurs in two consecutive layers.

\begin{proposition}\label{prop:walsh-sections}
Equip $R_i$ with its Euclidean norm. Then $\|J_i:R_i\to X_0\|\le C$ and
\begin{equation}\label{wb-head}
 \sum_{i\le k}H_i(y_i)^2\le Cw_{k+1}^2\sum_{i\le k+1}N_i(y_i)^2,
 \quad \|L_i:X_0\to R_i\|\le Cw_i .
\end{equation}
Consequently,
\begin{equation}\label{wb-distance}
       d_n(X_0)\le Cw_{k+1}\quad(r_{k-1}<n\le r_k).
\end{equation}
On the closed span of the links of index greater than $i$, every subspace of dimension at most $r_i$ has Euclidean distance at most $w_{i+1}$.
\end{proposition}

\begin{proof}
Let $H_{R,i}(z)=\sqrt{r_i/m_i}\|P_i z\|_2$ and $H_{S,i}(z)=\sqrt{r_{i-1}/m_i}\|Q_i z\|_2$. Applying \eqref{eq:link-Q-bound} on the $i$th layer and using \eqref{wb-parameters}, we obtain
\begin{equation}\label{wb-endpoint}
 H_{S,i}(z)\le\sqrt2\,r_{i-1}^{\frac{\theta_i}{2}}N_i(z)
              =\sqrt2\, w_i N_i(z)\quad(i\ge2).
\end{equation}
To estimate the $R_i$ component of $y_i$, we use the $S_{i+1}$ component of $y_{i+1}$. By \eqref{wb-link},
\[
 Q_{i+1}y_{i+1}=-c_iU_iL_iy,\quad
 H_{S,i+1}(y_{i+1})^2
 =\frac{r_i c_i^2}{m_{i+1}}\|L_i y\|_2^2
 =\frac{b_i}{b_{i+1}}H_{R,i}(y_i)^2 .
\]
Since $\Pi_i y_i=0$ and $b_{i+1}\le b_i$, it follows from \eqref{wb-endpoint} that
\begin{align*}
 \sum_{i\le k} H_i(y_i)^2
 \le& 2\sum_{i=2}^{k+1}H_{S,i}(y_i)^2
 \le 4w_{k+1}^2\sum_{i\le k+1}N_i(y_i)^2,\\
 \|L_iy\|_2^2=&2H_{R,i}(y_i)^2
 \le 4w_{i+1}^2N_{i+1}(y_{i+1})^2\le 9w_i^2\|y\|_0^2 .
\end{align*}
For $u\in R_i$, the two layers of $J_i u$ have squared Hilbert norms $\|u\|_2^2/2$ and $(b_i/b_{i+1})\|u\|_2^2/2$. As $N_j\le\sqrt3 H_j$, we have
\[
 \|J_i u\|_0^2\le\frac{3}{2}\left(1+\frac{b_i}{b_{i+1}}\right)\|u\|_2^2\le C\|u\|_2^2 .
\]

Let $E\subset X_0$ have dimension $n$ as in \eqref{wb-distance}. For $j>k$ let $E_j=\{y_j:y\in E\}$ and $p_j=\dim E_j$. For $p_j>0$, we apply Lemma~\ref{lem:contact-points} to $E_j$. Rescaling the optimal Hilbert norm and using \eqref{wb-local}, we obtain
\[
 N_j(z)\le |z|_{E,j}\le p_j^{\frac{\theta_j}{2}}N_j(z)\quad(z\in E_j).
\]
We omit zero images. Since $p_j\le n$, \eqref{wb-parameters} implies $p_j^{\theta_j/2}\le n^{\theta_j/2}\le r_k^{\theta_{k+1}/2}=w_{k+1}$. The square root of
\[
        3\sum_{j\le k}H_j(y_j)^2+\sum_{j>k}|y_j|_{E,j}^2
\]
defines a Hilbert norm on $E$. Indeed, the sum converges by the preceding estimate and \eqref{wb-head}, and the resulting norm lies between $\|y\|_0$ and $Cw_{k+1}\|y\|_0$. For the last assertion, $y_j=0$ for $j\le i$ on the indicated span by \eqref{wb-link}. When $\dim E\le r_i$ we have
\[
 \|y\|_0^2\le \sum_{j>i}|y_j|_{E,j}^2
 \le r_i^{\theta_{i+1}}\sum_{j>i}N_j(y_j)^2=w_{i+1}^2\|y\|_0^2 .
\]
\end{proof}

For the Hilbert--Schmidt estimate below we need a random vector on each link with identity covariance.

\begin{lemma}\label{lem:walsh-isotropy}
Let $\varepsilon$ be a vector of independent symmetric signs on $D_i$, and let $\zeta=P_i\varepsilon$. Then $\mathbb E(\zeta\zeta^*)=I_{R_i}$ on $R_i$, and
\begin{equation}\label{wb-sign}
            \mathbb E\|J_i\zeta\|_0^2\le C\frac{r_i}{w_i^2}.
\end{equation}
\end{lemma}

\begin{proof}
We apply Lemma~\ref{lem:link-moment} to the basic norm $\|\cdot\|_0$. Here $2/3\le b_{i+1}/b_i\le1$. Since $2i+1\le i^2+5$, we have $h_{i+1}\le h_i^2$. Thus $h_i\ge64$ implies
\[
 M_i=\log(2m_{i+1})=(h_{i+1}+2)\log 2
 \le (h_i^2+2)\log 2\le 2^{h_i}=r_i .
\]
Also $M_i\le A_{i+1}$. By \eqref{wb-parameters},
\[
 \theta_{i+1}\le\theta_i,\quad
 M_i^{\theta_{i+1}}\le C,\quad
 \omega_i=r_i^{\frac{\theta_{i+1}}{2}}=w_{i+1}\ge w_i .
\]
Both assertions follow from \eqref{eq:link-moment}.
\end{proof}

We next estimate scalar multipliers on the links. We shall use both sharp cutoffs and finitely supported multipliers that vary slowly with the link index.

\begin{lemma}\label{lem:walsh-multipliers}
For a bounded scalar sequence $a$, define $M_aJ_i u=a_i J_i u$ on $\mathcal A$. Whenever the right-hand side is finite,
\begin{equation}\label{wb-cut}
 \|M_a\|_{X_0\to X_0}\le
       \|a\|_\infty+C\sup_{i\ge2} w_i|a_i-a_{i-1}|.
\end{equation}
The same estimate holds on the completion in any norm of the form
\[
       \left(\|y\|_0^2+\sum_i p_i(L_i y)^2\right)^{\frac{1}{2}},
\]
where $p_i$ is a seminorm on $R_i$.
\end{lemma}

\begin{proof}
For $y\in\mathcal A$ we have $L_iM_a y=a_i L_i y$. By \eqref{wb-link},
\[
 (M_a y)_1=a_1 y_1,\quad
 (M_a y)_i=a_i y_i-(a_i-a_{i-1})Q_i y_i\quad(i\ge2).
\]
Using \eqref{wb-endpoint}, we obtain
\[
 N_i(Q_i z)\le\sqrt3 H_{S,i}(z)\le\sqrt6 w_i N_i(z)\quad(i\ge2).
\]
The triangle inequality in the $\ell_2$-sum proves \eqref{wb-cut} on $\mathcal A$. Since $p_i(L_i M_a y)=|a_i|p_i(L_i y)$, the additional sum of squares for $M_a y$ is at most $\|a\|_\infty^2$ times that for $y$. The same operator estimate thus holds in the enlarged norm, and both estimates extend by continuity.
\end{proof}

In particular, the multipliers $M_{>i}$ and $M_{<i}$ with symbols $\mathbf 1_{\{j>i\}}$ and $\mathbf 1_{\{j<i\}}$ satisfy
\[
 \|M_{>i}\|\le1+Cw_{i+1},\quad
 \rank M_{<i}\le \sum_{j<i}r_j\le(i-1)r_{i-1}=o(r_i).
\]
As $w_i\le2+\log(i+2)$, the series $\sum_i 1/w_i$ diverges. For $k\ge1$ let
\[
 a_i^{(k)}=
 \begin{cases}
 1,&i\le k,\\
 \max\left\{0,1-\frac{1}{k}\displaystyle\sum_{j=k+1}^i\frac{1}{w_j}\right\},&i>k.
 \end{cases}
\]
Each sequence has finite support and $w_i|a_i^{(k)}-a_{i-1}^{(k)}|\le1/k$ for $i\ge2$. By \eqref{wb-cut} the operators
\begin{equation}\label{eq:link-contractions}
 T_k=\frac{M_{a^{(k)}}}{1+\frac{C}{k}}
\end{equation}
are finite-rank contractions on either completion. For $z\in\mathcal A$ we have $M_{a^{(k)}}z=z$ for all sufficiently large $k$. Thus for every $y$ in the completion,
\[
 \limsup_{k\to\infty}\|T_k y-y\|
 \le 2\|y-z\|+\limsup_{k\to\infty}\|T_k z-z\|=2\|y-z\|.
\]
By density, $T_k y\to y$.

We now use the column identity to express the difference of two consecutive normalized traces in terms of the coordinates on a single layer.

\begin{proposition}\label{prop:walsh-traces}
Let $X$ be the completion of $\mathcal A$ in any norm dominating $\|\cdot\|_0$. For $T\in\mathcal L(X)$ put
\[
 \sigma_i(T)=\frac{1}{r_i}\tr(L_iTJ_i).
\]
Then for $i\ge2$,
\begin{equation}\label{wb-trace}
          \sigma_i(T)-\sigma_{i-1}(T)=\nu_i\sum_{s\in D_i}\delta_s(Tx_s).
\end{equation}
In particular, if $m_i^{-1}\sum_{s\in D_i}\|x_s\|_X\le B$, then
\[
          |\sigma_i(T)-\sigma_{i-1}(T)|\le \sqrt6\,B\,\frac{\|T\|}{w_i} .
\]
\end{proposition}

\begin{proof}
By \eqref{wb-columns} and \eqref{wb-head}, the functionals $\delta_s$ and the maps $L_i$ extend continuously to $X$. Each $J_i$ is continuous since its domain is finite dimensional. Hence \eqref{eq:link-difference} extends to $X$. Composing on the left with $T$, we obtain
\[
 \frac{TJ_iL_i}{r_i}-\frac{TJ_{i-1}L_{i-1}}{r_{i-1}}
 =\nu_i\sum_{s\in D_i}\delta_s(\cdot)\,T x_s .
\]
For an orthonormal basis $(u_j)$ of $R_i$ we have
\[
 TJ_iL_i=\sum_{j=1}^{r_i}\langle L_i(\cdot),u_j\rangle\,TJ_i u_j,
\]
\[
 \tr(TJ_iL_i)=\sum_{j=1}^{r_i}\langle L_iTJ_i u_j,u_j\rangle=\tr(L_iTJ_i),
\]
since $\tr(f(\cdot)x)=f(x)$. Taking traces proves \eqref{wb-trace}. Finally,
\[
 |\sigma_i(T)-\sigma_{i-1}(T)|
 \le \sqrt6\,\nu_i\|T\|\sum_{s\in D_i}\|x_s\|_X
 \le\frac{\sqrt6\,B}{w_i}\|T\|.
\]
\end{proof}

\subsection{Rigidity of the auxiliary blocks}\label{sec:rigidity}

To prove \eqref{axiom-binary}, we shall compare each compressed projection with a scalar matrix. We measure the error by summing the singular values truncated at one. For an operator $A$ on $\K^r$, let $s_j(A)$ denote its singular values in decreasing order in the standard Euclidean structure and let
\[
 \kappa(A)=\sum_{j=1}^r\min\{1,s_j(A)\}.
\]
This is the functional $\|\cdot\|_{c_0}$ of \cite[p.~85]{Szarek}. Write $\|D\|_{S_1}=\sum_j s_j(D)$ for the trace norm.
We shall use the identity
\begin{equation}\label{eq:spectral-split}
 \kappa(A)=\min_{A=R+D}\bigl(\rank R+\|D\|_{S_1}\bigr).
\end{equation}
Indeed, suppose $\rank R=k$. For $1\le j\le r-k$, intersect $\ker R$ with the orthogonal complement of the first $j-1$ right singular vectors of $D$. On this subspace of codimension at most $k+j-1$,
\[
 |Ax|_2=|Dx|_2\le s_j(D)|x|_2 .
\]
It meets the span of the first $k+j$ right singular vectors of $A$ in a nonzero vector, so $s_{j+k}(A)\le s_j(D)$. Thus
\[
 \kappa(A)\le k+\sum_{j=1}^{r-k}s_{j+k}(A)\le k+\|D\|_{S_1}.
\]
Equality holds in \eqref{eq:spectral-split} when $R$ is the part of the singular value decomposition of $A$ corresponding to singular values greater than one. Adding minimizing decompositions and using the triangle inequality for the trace norm, we obtain
\[
 \kappa(A+B)\le \kappa(A)+\kappa(B),\quad
 \kappa(A)\le\min\{\rank A,\|A\|_{S_1}\}.
\]

We use the construction in \cite[Theorem~2.1 and Corollary~2.3]{Szarek} to control operators on each auxiliary block.
\begin{lemma}\label{lem:rigid-input}
Let $r\ge1$, $2\le q\le4$ and $0<\delta<1$. Let $\alpha=1/2-1/q$ and $W=r^\alpha$. There are $N\le2r$ vectors $v_j\in\mathbb R^r$, $|v_j|_2\le1$, such that the norm
\[
 \|u\|_G=W\left(\sum_{j=1}^N|\langle u,v_j\rangle|^q\right)^{\frac{1}{q}}
 \quad(u\in\K^r)
\]
has the following properties over both $\mathbb R$ and $\mathbb C$. The pairing is linear in $u$.
\begin{enumerate}
\item If $\|A:G\to G\|\le c'(\delta)W$, there is a scalar $\lambda\in\K$ with $\kappa(A-\lambda I)\le\delta r$.
\item For every operator $B:G\to G$ and every $0<\eta<1$,
\[
 \frac{\kappa(B)}{r}\le \eta+c_0(\eta)\frac{\gamma_2(B)}{W},
\]
where $\gamma_2(B)$ denotes the infimum of $\|U\|\|V\|$ over factorizations $B=VU$ through a Hilbert space over $\K$.
\item The rows include, up to signs, the coordinate vectors and $|u|_2\le\|u\|_G$.
\end{enumerate}
Here $G=(\K^r,\|\cdot\|_G)$. The constant $c'(\delta)>0$ depends only on $\delta$. For each $\eta$, the same $c_0(\eta)$ works for all $r,q,\delta$ and both scalar fields.
\end{lemma}

\begin{proof}
We first obtain the two operator estimates in the same Euclidean coordinates. For $n=r$ and tolerance $\delta/2$ take the real quotient $Q$ of $\ell_1^N$ in \cite[Theorem~2.1]{Szarek}. The columns $v_j$ of its quotient map satisfy
\[
 N\le2r,\quad B_1^r\subset B_Q=\operatorname{conv}\{\pm v_j:1\le j\le N\}\subset B_2^r .
\]
Since $e_\nu\in B_Q$ is an extreme point of $B_2^r$, some $v_j$ equals $\pm e_\nu$ for each $1\le\nu\le r$. In the proof of \cite[Corollary~2.3]{Szarek}, the embedding and the two norms on $\mathbb R^r$ are
\[
 \Phi u=(\langle u,v_j\rangle)_{j=1}^N,\quad
 \|u\|_{Q^*}=\|\Phi u\|_\infty,\quad
 \|u\|_{Y_q}=\|\Phi u\|_q .
\]
We track the constants as we pass from $Q$ to $Y_q$. Write $A'$ for the transpose in these coordinates. By \cite[Theorem~2.1(v) and Proposition~2.2]{Szarek}, for operators on $Q$ we have
\[
 \|A'\|_{Q\to Q}\le c(\frac{\delta}{2})\sqrt r
 \quad\Longrightarrow\quad
 \inf_\lambda\kappa(A'-\lambda I)\le \frac{\delta r}{2},
\]
where the infimum is attained since $\lambda\mapsto\kappa(A'-\lambda I)$ is continuous and equals $r$ for $|\lambda|>1+\|A'\|_{2\to2}$. We also have
\[
 \frac{\kappa(B')}{r}\le\eta+C_\eta r^{-\frac{1}{2}}\gamma_2(B':Q\to Q).
\]
Indeed, the proof of Proposition~2.2 uses the volume ratio bound $8$ and the absolute Grothendieck constant in Theorem~2.1(iii),(iv). In particular, there is a subspace of codimension at most $\eta r$ on which the Euclidean norm of $B'$ as an operator is at most $C_\eta r^{-1/2}\gamma_2(B')$. The displayed estimate follows by the min--max principle and is independent of the tolerance in (v).

Transposition preserves singular values and the Hilbert factorization norm on passing to the dual. Since
\[
 \|u\|_{Q^*}\le\|u\|_{Y_q}\le N^{\frac{1}{q}}\|u\|_{Q^*},
\]
both $\|A'\|_{Q\to Q}$ and $\gamma_2(B':Q\to Q)$ are at most $N^{1/q}$ times the corresponding quantities for $A,B$ on $Y_q$, respectively. Multiplying the norm of $Y_q$ by $W$ leaves both quantities unchanged. As $N^{1/q}/\sqrt r\le\sqrt2/W$, we obtain (1) over $\mathbb R$ with tolerance $\delta/2$ and $c'(\delta)=c(\delta/2)/\sqrt2$, and (2) with $c_{0,\mathbb R}(\eta)=\sqrt2 C_\eta$.

Over $\mathbb C$ we use the same real rows and the decomposition in the proof of \cite[Proposition~6.1]{Szarek}. The real space embeds isometrically and $\|\Re u\|_G,\|\Im u\|_G\le\|u\|_G$. For the real and imaginary parts $A_1,A_2$ of $A$, the real operator norms are at most $\|A\|$. Applying the real estimate with tolerance $\delta/2$ to each part, we obtain $\lambda_1,\lambda_2\in\mathbb R$ with
\[
 \kappa(A-(\lambda_1+i\lambda_2)I)
 \le\kappa(A_1-\lambda_1 I)+\kappa(A_2-\lambda_2 I)
 \le\delta r .
\]
Here the singular values of a real matrix are unchanged over $\mathbb C$ or on multiplication by $i$. For a complex factorization $B=VU$ through a Hilbert space $H$ we use the real factorizations through $H_{\mathbb R}$,
\[
 B_1=(\Re\circ V)U|_{\mathbb R^r},\quad
 B_2=(\Im\circ V)U|_{\mathbb R^r}.
\]
Their costs are at most $\|U\|\|V\|$. Applying (2) over $\mathbb R$ at $\eta/2$ and taking the infimum over $U,V$, we obtain
\[
 \frac{\kappa(B)}{r}
 \le\frac{\kappa(B_1)+\kappa(B_2)}{r}
 \le\eta+2c_{0,\mathbb R}(\frac{\eta}{2})\frac{\gamma_2(B)}{W} .
\]
We may increase $c_0(\eta)$ to cover both fields.

By the coordinate rows and H\"older's inequality,
\[
 \|u\|_G\ge W\|u\|_q\ge W r^{\frac{1}{q}-\frac{1}{2}}|u|_2=|u|_2 .
\]
\end{proof}

To estimate the distortion on the auxiliary blocks and their tails, we shall also need the following comparison for sections of $\ell_q^N$.
\begin{lemma}\label{lem:sections-q}
Let $2\le q\le4$. Every $k$-dimensional subspace of $\ell_q^N(\K)$ has Banach--Mazur distance at most $k^{1/2-1/q}$ from $\ell_2^k(\K)$.
\end{lemma}
\begin{proof}
We use Lewis' position \cite{Lewis}, in the formulation for real spaces in \cite[Theorem~4 of the author's manuscript]{Eskenazis}, and include the argument over both fields. In linear coordinates on a $k$-dimensional section the norm has the form
\[
 N(x)=\left(\sum_j|\langle x,b_j\rangle|^q\right)^{\frac{1}{q}},
 \quad x\in\K^k .
\]
We discard the zero rows. Since $N$ is a norm, the remaining vectors $b_j$ span $\K^k$. We minimize $F(D)=\sum_j |Db_j|_2^q$ subject to $|\det D|=1$. A basis chosen from the rows satisfies $|Db_j|_2\le F(D)^{1/q}$, so $\|D\|$ is bounded on each sublevel set. The constraint is closed, hence there is a minimizer $D$.

Let $z_j=Db_j$. For a traceless self-adjoint matrix $H$ and real $t$, the matrix $e^{tH}D$ is admissible since $\det e^{tH}=e^{t\tr H}=1$. Therefore
\[
 0=\left.\frac{d}{dt} F(e^{tH}D)\right|_{t=0}
   =q\tr(HB),\quad B=\sum_j |z_j|_2^{q-2}z_j z_j^* .
\]
Taking $H=B-cI$ with $c=\tr B/k>0$ yields $\tr((B-cI)^2)=0$, whence $B=cI$. For $u_j=z_j/|z_j|_2$ and $t_j=|z_j|_2^q/c$ we obtain
\[
 N(c^{-\frac{1}{q}}D^*x)^q=\sum_j t_j|\langle x,u_j\rangle|^q,\quad
 \sum_j t_j u_j u_j^*=I,\quad \sum_j t_j=k .
\]
In particular $\sum_j t_j|\langle x,u_j\rangle|^2=|x|_2^2$. Jensen's inequality with weights $t_j/k$ and the estimate $|\langle x,u_j\rangle|\le |x|_2$ imply, respectively,
\[
 k\left(\frac{|x|_2^2}{k}\right)^{\frac{q}{2}}
 \le \sum_j t_j|\langle x,u_j\rangle|^q
 \le |x|_2^{q-2}\sum_j t_j|\langle x,u_j\rangle|^2=|x|_2^q
\]
for $x\ne0$. Taking $q$th roots proves the comparison with constant $k^{1/2-1/q}$.
\end{proof}

As in \cite[Lemma~2.4]{Szarek}, we need to pass from an estimate for a matrix to one for its square. In our case the approximating scalar may vary with the matrix. We use the Hilbert--Schmidt norm to estimate both the scalar and the normalized trace.
\begin{lemma}\label{lem:clip-limit}
Suppose $S$ acts on $\K^r$, $\|S\|_{S_2}\le H\sqrt r$, and
\[
 \kappa(S-\lambda I)\le\delta r,\quad
 \kappa(S-S^2)\le\varepsilon r
\]
for some $\lambda\in\K$, $0<\delta\le1/2$ and $\varepsilon\ge0$. Here $\|S\|_{S_2}=(\sum_j s_j(S)^2)^{1/2}=(\tr(S^*S))^{1/2}$ is the Hilbert--Schmidt norm. Let $L=1+H/\sqrt{1-\delta}$. Then $|\lambda|\le L$ and
\begin{align*}
 \left|\frac{\tr S}{r}-\lambda\right|
 \le& H\sqrt\delta+L\delta,\\
 \min\{1,|\lambda(1-\lambda)|\}
 \le&\varepsilon+2(1+L)\delta .
\end{align*}
In particular, for bounded $H$ the distance of $r^{-1}\tr S$ from $\{0,1\}$ tends uniformly to zero as $\delta,\varepsilon\to0$.
\end{lemma}

\begin{proof}
Let $P$ be the orthogonal projection onto the span of the right singular vectors of $S-\lambda I$ with singular values greater than one. Let
\[
 R=(S-\lambda I)P,\quad D=(S-\lambda I)(I-P),\quad k=\rank P .
\]
By \eqref{eq:spectral-split},
\[
 k+\|D\|_{S_1}=\kappa(S-\lambda I)\le\delta r,\quad \|D\|_{2\to2}\le1 .
\]
For $x\in\ker P$, $|Sx|_2=|\lambda x+Dx|_2\ge(|\lambda|-1)|x|_2$. If $|\lambda|>1$, summing squares over an orthonormal basis of $\ker P$ yields
\[
 (1-\delta)r(|\lambda|-1)^2\le(r-k)(|\lambda|-1)^2\le\|S\|_{S_2}^2\le H^2r .
\]
Thus $|\lambda|\le L$ in either case. Since $\tr R=\tr(SP)-\lambda k$ and $|\tr(SP)|\le\|S\|_{S_2}\|P\|_{S_2}\le H\sqrt{rk}$ by Cauchy--Schwarz,
\[
 |\tr(S-\lambda I)|
 \le H\sqrt{rk}+|\lambda|k+\|D\|_{S_1}
 \le r(H\sqrt\delta+L\delta).
\]

Let $f(z)=z-z^2$ and $T=\lambda I+D$. As $S=T+R$, we have
\[
 f(S)-f(T)=R(I-S)-TR,\quad \rank(f(S)-f(T))\le2k.
\]
Also $\|D^2\|_{S_1}\le\|D\|_{2\to2}\|D\|_{S_1}$, by multiplying the rank-one terms in the singular value decomposition of $D$ on the left by $D$. Hence
\[
 \|f(T)-f(\lambda)I\|_{S_1}
 =\|(1-2\lambda)D-D^2\|_{S_1}
 \le 2(1+L)\|D\|_{S_1}.
\]
By subadditivity,
\begin{align*}
 r\min\{1,|f(\lambda)|\}
 =&\kappa(f(\lambda)I)\\
 \le&\kappa(f(S))+2k+2(1+L)\|D\|_{S_1}\\
 \le&r\bigl(\varepsilon+2(1+L)\delta\bigr).
\end{align*}
Once $\varepsilon+2(1+L)\delta<1$ we may remove the truncation. Using $\dist(\lambda,\{0,1\})^2\le|\lambda(1-\lambda)|$, we obtain
\[
 \dist\left(\frac{\tr S}{r},\{0,1\}\right)
 \le H\sqrt\delta+L\delta+\sqrt{\varepsilon+2(1+L)\delta}.
\]
Since $L\le1+\sqrt2 H$ for $\delta\le1/2$, convergence is uniform for bounded $H$.
\end{proof}

\subsection{The space and its finite-rank projections}\label{sec:construction}
We now add the norms from Lemma~\ref{lem:rigid-input} to the basic norm on the links. We keep the sequence $(w_i)$ and the ranks $r_i$ from Subsection~\ref{sec:links} and choose a nondecreasing sequence $(W_i)$ satisfying
\begin{equation}\label{eq:auxiliary-scales}
 1<W_i\le r_i^{\frac{1}{4}},\quad
 w_i^3=o(W_i),\quad
 \sup_{j\ge2}\frac{\log r_{j-1}}{\log r_j}\log W_j<\infty .
\end{equation}
The weights $w_i$ control the multipliers and traces, and $W_i$ determines the scale of the auxiliary norm on the $i$th link. Let
\[
 \alpha_i=\frac{\log W_i}{\log r_i},\quad
 \frac{1}{q_i}=\frac{1}{2}-\alpha_i .
\]
Then $2<q_i\le4$ and
\begin{equation}\label{rank-growth}
 \sup_i\sup_{j>i}r_i^{\alpha_j}<\infty,\quad
 \frac{1}{r_i}\sum_{j<i}r_j\to0 .
\end{equation}
Indeed, for $i<j$,
\[
 \log(r_i^{\alpha_j})\le\frac{\log r_{j-1}}{\log r_j}\log W_j,
 \quad \frac{1}{r_i}\sum_{k<i}r_k\le(i-1)2^{h_{i-1}-h_i}\quad(i\ge2).
\]
Constants may depend on the first supremum in \eqref{rank-growth}. Also $\alpha_j\to0$ since $\log r_{j-1}\to\infty$.

Since $W_i/w_i\to\infty$, choose increasing indices $i_j$, $j\ge2$, with $c'(1/j)W_i/w_i\ge j$ for $i\ge i_j$, where $c'$ is as in Lemma~\ref{lem:rigid-input}.

Let $\eta_i=1/j$ on $[i_j,i_{j+1})$ and $\eta_i=1/2$ for $i<i_2$. We apply the lemma in the Walsh coordinates of $R_i$ with parameters $r_i,q_i,\eta_i$, and let $\mathcal G_i$ denote $R_i$ with the resulting norm. We define
\begin{equation}\label{newnorm}
 \|y\|_X^2=\|y\|_0^2+\sum_i w_i^{-2}\|L_i y\|_{\mathcal G_i}^2
\end{equation}
on the algebraic sum of the links. We allow changes of signs of the Walsh coordinates in each $\mathcal G_i$. The isometry
\[
 y\mapsto \bigl((y_i)_i,(w_i^{-1}L_i y)_i\bigr)
 \in\left(\bigoplus_i(\K^{D_i},N_i)\right)_2
 \oplus_2\left(\bigoplus_i\mathcal G_i\right)_2
\]
identifies the completion $X$ with the closure of the image. This countable $\ell_2$-sum of finite-dimensional spaces is separable and reflexive, and hence so is $X$. By \eqref{newnorm} and Proposition~\ref{prop:walsh-sections},
\begin{equation}\label{maps}
 \|L_i:X\to \mathcal G_i\|\le w_i,\quad
 \|L_i:X\to (R_i,\|\cdot\|_2)\|\le Cw_i,\quad
 \|J_i:\mathcal G_i\to X\|\le C .
\end{equation}
For the last inequality we used $L_jJ_i=0$ when $j\ne i$ and Lemma~\ref{lem:rigid-input}(3), which imply
\[
 \|J_i u\|_X^2=\|J_i u\|_0^2+w_i^{-2}\|u\|_{\mathcal G_i}^2
 \le C\|u\|_2^2+w_i^{-2}\|u\|_{\mathcal G_i}^2\le C\|u\|_{\mathcal G_i}^2 .
\]

We now choose the signs of the Walsh coordinates to control consecutive traces.

\begin{lemma}\label{rotation}
The signs of the Walsh coordinates in each $\mathcal G_i$ can be chosen so that, for every $T\in\mathcal L(X)$, the functionals $\sigma_i(T)=r_i^{-1}\tr(L_iTJ_i)$ satisfy
\begin{align}
 |\sigma_i(T)-\sigma_{i-1}(T)|\le& C\frac{\|T\|}{w_i} &&(i\ge2),\label{jump}\\
 \|L_iTJ_i\|_{S_2}\le& C\|T\|\sqrt{r_i} &&(i\ge1).\label{HS}
\end{align}
\end{lemma}

\begin{proof}
For independent symmetric signs $\varepsilon_s$ and arbitrary scalar coefficients we have
\begin{equation}\label{eq:fourth-rows}
 \E\left|\sum_s\varepsilon_s a_s\right|^4
 =\left(\sum_s|a_s|^2\right)^2
 +4\sum_{s<t}\bigl(\Re(a_s\overline{a_t})\bigr)^2
 \le 3\left(\sum_s|a_s|^2\right)^2
\end{equation}
by expanding the square of $|\sum_s\varepsilon_s a_s|^2$. Fix $i$ and put $r=r_i$, $q=q_i$. By Lemma~\ref{lem:walsh-columns}, each nonzero $v=L_i x_s$ has length at most $Cw_i$ and all its Walsh coordinates have modulus $\|v\|_2/\sqrt r$. Let $D$ be a diagonal matrix of independent signs in this basis. For each row $v_j$ defining $\mathcal G_i$, we obtain from \eqref{eq:fourth-rows}
\[
 \E|\langle Dv,v_j\rangle|^q
 \le 3^{\frac{q}{4}}r^{-\frac{q}{2}}\|v\|_2^q
\]
since $\|v_j\|_2\le1$. By concavity and $W_i=r^{1/2-1/q}$,
\[
 \E\|Dv\|_{\mathcal G_i}^2
 \le \sqrt3 W_i^2(2r)^{\frac{2}{q}}r^{-1}\|v\|_2^2\le C\|v\|_2^2.
\]
For $h=i,i+1$ the expected average of $\|DL_i x_s\|_{\mathcal G_i}$ over $s\in D_h$ is therefore at most $Cw_i$. For each $i$ choose a sign matrix for which the sum of the two averages is at most its expectation, hence at most $2Cw_i$. This choice involves only the norm on $R_i$. Replace the norm by $u\mapsto\|Du\|_{\mathcal G_i}$. Conjugation by $D$ preserves singular values and, under this isometry, Hilbert factorization norms. The coordinate rows remain coordinate rows up to signs. Thus Lemma~\ref{lem:rigid-input} still applies. For $s\in D_h$ only $L_{h-1}x_s$ and $L_hx_s$ can be nonzero. By \eqref{newnorm} and \eqref{wb-columns},
\[
 \frac{1}{m_h}\sum_{s\in D_h}\|x_s\|_X
 \le C+\sum_{\substack{i\in\{h-1,h\}\\ i\ge1}}
 \frac{1}{w_i m_h}\sum_{s\in D_h}\|L_ix_s\|_{\mathcal G_i}\le C.
\]
Since $\|\cdot\|_X\ge\|\cdot\|_0$, Proposition~\ref{prop:walsh-traces} proves \eqref{jump}.

We next turn to \eqref{HS}. Let $\varepsilon$ be a vector of independent symmetric signs on $D_i$ and $\zeta=P_i\varepsilon$. Each signed row $v$ before multiplication by $W_i$ is real in Walsh coordinates and $\|v\|_2\le1$. Identifying it with a vector of $R_i\subset\K^{D_i}$, we have $\langle\zeta,v\rangle=\sum_{s\in D_i}\varepsilon_s v(s)$. Thus by \eqref{eq:fourth-rows}, $\E|\langle\zeta,v\rangle|^4\le3$. For the signed rows $(v_j)$, concavity of $t^{2/q_i}$ and $q_i\le4$ imply
\[
 \E\|\zeta\|_{\mathcal G_i}^2
 \le W_i^2\left(\sum_j\E|\langle\zeta,v_j\rangle|^{q_i}\right)^{\frac{2}{q_i}}
 \le C W_i^2(2r_i)^{\frac{2}{q_i}}\le C r_i .
\]
Combining this with \eqref{wb-sign}, we obtain
\begin{equation}\label{eq:rotated-moment}
 \E\|J_i\zeta\|_X^2
 =\E\|J_i\zeta\|_0^2+w_i^{-2}\E\|\zeta\|_{\mathcal G_i}^2
 \le C \frac{r_i}{w_i^2} .
\end{equation}
For $S=L_iTJ_i$ we use the Euclidean norm on $R_i$ at the output of $L_i$. Lemma~\ref{lem:walsh-isotropy} and \eqref{maps} now yield
\[
 \|S\|_{S_2}^2=\tr\bigl(S(\E\zeta\zeta^*)S^*\bigr)
 =\E\|S\zeta\|_2^2
 \le C w_i^2\|T\|^2\E\|J_i\zeta\|_X^2\le C\|T\|^2r_i.
\]
\end{proof}

For each admissible choice of weights we fix the coordinates found in Lemma~\ref{rotation}. We next use \eqref{eq:rotated-moment} to obtain a lower bound for the distortion of a single link. The upper estimates will also apply to the tails.

\begin{proposition}\label{geom}
The space $X$ has the metric approximation property. Its local distances satisfy
\begin{equation}\label{eq:auxiliary-distortion}
 d_{r_i}(X)\ge cW_i\quad(i\ge1),\quad
 d_n(X)\le C\max\{w_{k+1},W_k\}\quad(r_{k-1}<n\le r_k).
\end{equation}
For each fixed $n$, $d_n(M_{>i}X)$ tends to one as $i\to\infty$.
\end{proposition}

\begin{proof}
Apply Lemma~\ref{lem:walsh-multipliers} with $p_i(u)=w_i^{-1}\|u\|_{\mathcal G_i}$. The finite-rank contractions in \eqref{eq:link-contractions} converge strongly to $I_X$, hence uniformly on compact sets by a finite net argument.

Fix $i$. In the construction of Lemma~\ref{lem:rigid-input}, the rows defining $\mathcal G_i$ include, up to signs, a Euclidean orthonormal basis. This remains true after the changes of signs in Lemma~\ref{rotation}. For the vectors $a_1,\ldots,a_{r_i}$ of this basis, $\|a_j\|_{\mathcal G_i}\ge W_i$. By \eqref{newnorm} and $L_iJ_i=I_{R_i}$, $\|J_i a_j\|_X\ge W_i/w_i$. Let $h$ be a Hilbert norm on $J_iR_i$ with $\|\cdot\|_X\le h\le D\|\cdot\|_X$. Let $B$ be the positive matrix on $R_i$ with $h(J_i u)^2=\langle Bu,u\rangle$. The random vector $\zeta=P_i\varepsilon$ has covariance $I_{R_i}$. Hence $\E\,h(J_i\zeta)^2=\tr(B\E\zeta\zeta^*)=\tr B$. By \eqref{eq:rotated-moment},
\[
 r_i(\frac{W_i}{w_i})^2\le\sum_{j=1}^{r_i} h(J_i a_j)^2
    =\mathbb E\,h(J_i\zeta)^2
    \le \frac{CD^2r_i}{w_i^2} .
\]
Taking the infimum over $D$ on $J_iR_i$ proves
\begin{equation}\label{eq:distorted-link}
 d_{r_i}(X)\ge d(J_iR_i,\ell_2^{r_i})\ge c W_i.
\end{equation}

Let $E\subset X$ have dimension $r_{k-1}<n\le r_k$. Let $R:X\to X_0$ denote the contraction induced by the identity on $\mathcal A$. On $R(E)$ and $L_i(E)$ choose Hilbert norms $h_0$ and $h_i$, respectively, omitting zero images. If each comparison lies between one and $D$, then by \eqref{newnorm}
\[
 \|y\|_X^2\le h_0(Ry)^2+\sum_i w_i^{-2}h_i(L_i y)^2\le D^2\|y\|_X^2
 \quad(y\in E).
\]
The middle expression is the squared norm of the linear map $y\mapsto(Ry,(w_i^{-1}L_i y)_i)$ into the Hilbert sum of these images. Since $\dim R(E)\le n$ and $\dim L_i(E)\le\min\{n,r_i\}$, we deduce from \eqref{wb-distance}, Lemma~\ref{lem:sections-q} and \eqref{rank-growth} that
\[
 d_n(X)\le\max\bigl\{d_n(X_0),\ \max_{i\le k}W_i,\
                               \sup_{j>k}r_k^{\alpha_j}\bigr\}
                 \le C\max\{w_{k+1},W_k\}.
\]
For the tail $M_{>i}X$ we use the individual physical layers in place of $X_0$. By \eqref{wb-link}, only physical and auxiliary coordinates of index $j>i$ occur. Applying the same comparison to their images, of dimensions at most $n$, we obtain from \eqref{wb-local} and Lemma~\ref{lem:sections-q}
\begin{equation}\label{tail-euclidean}
 d_n(M_{>i}X)\le
       \max\{\sup_{j>i} n^{\frac{\theta_j}{2}},\ \sup_{j>i} n^{\alpha_j}\}.
\end{equation}
Both exponents tend to zero by \eqref{wb-parameters} and \eqref{eq:auxiliary-scales}. Since $M_{>i}X$ contains $J_jR_j$ for every $j>i$, it is infinite dimensional and $d_n(M_{>i}X)\ge1$ for every $n$. For fixed $n$ the right-hand side of \eqref{tail-euclidean} tends to one.
\end{proof}

\subsection{Separation from finite-rank projections}

For the application to direct sums we include operators arising as diagonal blocks of projections.

\begin{proposition}\label{projection-test}
Let $\mathcal F$ be a nonempty bounded family of operators on $X$ and suppose
\[
 e_i:=\sup_{T\in\mathcal F}\frac{\kappa(L_i(T-T^2)J_i)}{r_i}\to0.
\]
Then $\sup_{T\in\mathcal F}\dist(\sigma_i(T),\{0,1\})\to0$. If each $T\in\mathcal F$ is compact, then
\[
 \sup_{T\in\mathcal F}|\sigma_i(T)|\to0.
\]
In this case $I_X$ lies outside the weak operator closure of the absolutely convex hull of $\mathcal F$.
\end{proposition}

\begin{proof}
\emph{Step 1. The defect of the compression.} Choose $K\ge1$ with $\|T\|\le K$ for every $T\in\mathcal F$ and put $\widehat T_i=L_iTJ_i$. By \eqref{maps} and the choice of $\eta_i$, there exists $i_0(K)$ with
\[
 \|\widehat T_i:\mathcal G_i\to\mathcal G_i\|\le CKw_i\le c'(\eta_i)W_i
 \quad(i\ge i_0(K)).
\]
By Lemma~\ref{lem:rigid-input}(1), for every such $i$ and $T$ there is a scalar $\lambda_i(T)$ with
\[
 \kappa(\widehat T_i-\lambda_i(T)I)\le\eta_i r_i .
\]

We estimate $\kappa(\widehat T_i-\widehat T_i^2)$. By Lemma~\ref{lem:walsh-multipliers}, the identity $I_X=M_{<i}+J_iL_i+M_{>i}$ extends from finite sums to $X$. Inserting this identity between the factors of $T^2$, we obtain
\[
  \widehat T_i-\widehat T_i^2=L_i T M_{<i}T J_i + L_i T M_{>i}T J_i + L_i(T-T^2)J_i .
\]
The first term has rank at most $\sum_{j<i}r_j=o(r_i)$. For the second term $B_i'$, let
\[
 E_i=M_{>i}TJ_iR_i\subset M_{>i}X,\quad \dim E_i\le r_i .
\]
If $E_i=\{0\}$, then $B_i'=0$. Otherwise \eqref{tail-euclidean}, \eqref{wb-parameters} and \eqref{rank-growth} allow us to choose an isomorphism $D_i':E_i\to\ell_2^{\dim E_i}$ with
\[
 \|D_i'\|\|(D_i')^{-1}\|\le
 \max\left\{r_i^{\frac{\theta_{i+1}}{2}},\sup_{j>i}r_i^{\alpha_j}\right\}\le Cw_{i+1}.
\]
We factor through this Hilbert space. Using \eqref{maps} and $\|M_{>i}\|\le1+Cw_{i+1}$ from \eqref{wb-cut}, we obtain
\begin{align*}
 B_i'=&\bigl(L_iT|_{E_i}(D_i')^{-1}\bigr)\bigl(D_i'M_{>i}TJ_i\bigr),\\
 \gamma_2(B_i':\mathcal G_i\to\mathcal G_i)
 \le& Cw_i K\,\|(D_i')^{-1}\|\|D_i'\|(1+Cw_{i+1})K
 \le CK^2 w_i w_{i+1}^2 .
\end{align*}
Consequently, for every $0<a<1$, subadditivity and Lemma~\ref{lem:rigid-input}(2) imply
\[
 \frac{\kappa(\widehat T_i-\widehat T_i^2)}{r_i}
 \le e_i+\frac{\sum_{j<i}r_j}{r_i}
      +a+C(a)K^2\frac{w_i w_{i+1}^2}{W_i}.
\]
For fixed $a$, the constant $C(a)$ comes from Lemma~\ref{lem:rigid-input}(2) and is independent of $i$ and of the tolerance $\eta_i$ in part (1). We take the supremum over $\mathcal F$ and then the upper limit in $i$. The result is at most $a$ since $w_{i+1}\le3w_i/2$ and $w_i^3=o(W_i)$. Letting $a\downarrow0$, we obtain $\kappa(\widehat T_i-\widehat T_i^2)=o(r_i)$ uniformly on $\mathcal F$.

\emph{Step 2. Proximity of the traces to zero or one.} By \eqref{HS}, $\|\widehat T_i\|_{S_2}\le CK\sqrt{r_i}$. Since $\eta_i\to0$, Lemma~\ref{lem:clip-limit} applied to the scalar approximations above gives
\[
 \sup_{T\in\mathcal F}\dist(\sigma_i(T),\{0,1\})\longrightarrow0 .
\]

\emph{Step 3. Pointwise convergence on compact operators.} By the trace norm inequality and Cauchy--Schwarz applied to the nonzero singular values of a square matrix $B$, we have $|\tr B|\le\|B\|_{S_1}\le\sqrt{\rank B}\,\|B\|_{S_2}$. Applying this to $B=L_iTJ_i$ and using \eqref{HS}, we obtain $\|\sigma_i\|\le C$. For a finite-rank operator $A$ we obtain
\[
 |\sigma_i(A)|\le r_i^{-1}\sqrt{\rank A}\,\|L_i A J_i\|_{S_2}
 \le C\|A\|\sqrt{\frac{\rank A}{r_i}}\to0.
\]
Since $X$ has MAP by Proposition~\ref{geom}, every compact operator on $X$ is a norm limit of finite-rank operators. Hence $\sigma_i(T)\to0$ for each compact $T$.

\emph{Step 4. Uniform convergence on the family.} Suppose now that every $T\in\mathcal F$ is compact. By \eqref{jump} the successive differences $\sigma_{i+1}-\sigma_i$ tend to zero uniformly on $\mathcal F$. Thus, once the traces lie in two sufficiently small disks about $0$ and $1$, no sequence $(\sigma_i(T))_i$ can pass from one disk to the other. Step 3 determines the disk for each $T$, while Step 2 and \eqref{jump} give a common starting index. Each $\sigma_i$ is a finite sum of matrix coefficients and $\sigma_i(I_X)=1$ since $L_iJ_i=I_{R_i}$. Lemma~\ref{lem:uniform-separation} now gives both conclusions.
\end{proof}

We can now choose the weights.

\begin{proposition}\label{prop:slow-projections}
For every positive sequence $g(n)\to\infty$, the weights in \eqref{newnorm} can be chosen so that $d_n(X)\to\infty$ and $d_n(X)=o(g(n))$. For each finite $K\ge1$ there is an $m_0(K)$ such that for $m\ge m_0(K)$ we have
\begin{equation}\label{eq:projection-separator}
 \sigma_m(I_X)=1,\quad
 \sup_{P\in\mathcal P_K(X)}|\sigma_m(P)|\le\frac{1}{4} .
\end{equation}
\end{proposition}

\begin{proof}
For the given $g$ let $g_*(i)=\inf_{n\ge i}g(n)$ and take
\[
 u_i=\min\{2+\log(i+2),\,2+g_*(i)^{\frac{1}{8}}\},\quad
 w_1=2,\quad w_{i+1}=\min\{u_{i+1},\frac{3w_i}{2}\},\quad W_i=w_i^4 .
\]
Since $u_i$ increases to infinity, $2\le w_i\le u_i$ and $w_i\le w_{i+1}\le3w_i/2$. A bounded sequence $w_i$ would satisfy $w_{i+1}=3w_i/2$ eventually, so $w_i\to\infty$. As $w_i\le i+3\le 2^{i+1}$ and $16(i+1)\le h_i$, we have
\[
 W_i\le 2^{4(i+1)}\le r_i^{\frac{1}{4}},\quad
 \frac{w_i^3}{W_i}\to0,\quad
 \frac{\log r_{j-1}}{\log r_j}\log W_j
 \le 2^{1-2j}\,4(j+1)\log 2 .
\]
Thus \eqref{eq:auxiliary-scales} holds. Applying Proposition~\ref{projection-test} to $\mathcal P_K(X)$, we obtain \eqref{eq:projection-separator} since $e_i=0$ for every $i$.

For $r_{k-1}<n\le r_k$ with $k$ large, $n\ge k+1$, so $g_*(k+1)\le g(n)$. By Proposition~\ref{geom},
\[
 d_n(X)\le C\max\{w_{k+1},w_k^4\}
 \le C(2+g(n)^{\frac{1}{8}})^4
 \le C(1+\sqrt{g(n)})=o(g(n)).
\]
On the other hand, \eqref{eq:auxiliary-distortion} implies $d_{r_i}(X)\ge cW_i\to\infty$. Monotonicity therefore implies $d_n(X)\to\infty$.
\end{proof}

\subsection{Prescribed bounds for subquotients}\label{sec:consequences}

We use the averaging argument of Lindenstrauss and Tzafriri \cite{LT} in the form given by Johnson and Szankowski \cite[Lemmas~1 and~2 and Theorem~2.1]{JS}. For $t>0$ let $\ell(t)$ be the number of successive base-two logarithms needed to reach a number at most $2$.

\begin{lemma}\label{lem:one-scale-uap}
Let $\lambda>1$, $\varepsilon=(1-\lambda^{-1})/2$ and $\delta_\lambda=\varepsilon^2/32$. If an infinite-dimensional reflexive real Banach space $E$ satisfies
\[
 d_2(E)<1+\delta_\lambda,\quad d_n(E)=o\bigl(1+\log(1+\ell(n))\bigr),
\]
then $E$ has the $\lambda$-UAP. The rank bound depends only on $\lambda$ and a majorant of the $d_n(E)$ satisfying the same growth condition.
\end{lemma}

\begin{proof}
Put $\delta=\delta_\lambda$, $A=3/\delta$ and $\beta=1-\delta/2$. For $x,y\in B_E$ with $\|x-y\|\ge\varepsilon$, apply the parallelogram identity in a Hilbert norm $|\cdot|$ on their span with $\|z\|\le|z|\le(1+\delta)\|z\|$. Then
\begin{equation}\label{eq:one-scale-midpoint}
 \left\|\frac{x+y}{2}\right\|^2
 \le\frac{|x|^2+|y|^2}{2}-\frac{|x-y|^2}{4}
 \le (1+\delta)^2-\frac{\varepsilon^2}{4}<(1-2\delta)^2.
\end{equation}
Define
\begin{equation}\label{eq:averaging-ranks}
 k_0(n)=n,\quad k_{j+1}(n)=k_j(n)+k_j\bigl(n+\lfloor A^{k_j(n)}\rfloor\bigr).
\end{equation}
For every $n$-dimensional $F\subset E$ and $j\ge0$ we claim there is an operator $T$ on $E$ with
\begin{equation}\label{eq:average-bound}
 T|_F=I_F,\quad \rank T\le k_j(n),\quad
 \|T\|\le\max\{\lambda,2\beta^j d_{4^{k_j(n)}}(E)\}.
\end{equation}
For $j=0$ the least norm of a projection onto $F$ is at most $2d_{4^n}(E)$ by \cite[Corollary~1, p.~1993]{JS}. The minimum is attained since bounded closed balls in $\mathcal L(E)$ are weak operator compact by reflexivity and the projection conditions $T(E)\subset F$, $T|_F=I_F$ are weak operator closed.

Suppose \eqref{eq:average-bound} holds at $j$ in all dimensions. Put
\[
 a=k_j(n),\quad n'=n+\lfloor A^a\rfloor,\quad
 \Lambda=\max\{\lambda,2\beta^j d_{4^{k_{j+1}(n)}}(E)\}.
\]
Since $k_{j+1}(n)=a+k_j(n')$, $\Lambda$ is a common upper bound for the norms at step $j$ in dimensions $n$ and $n'$. Take $T$ as in \eqref{eq:average-bound}. If $\Lambda=\lambda$, this $T$ suffices at $j+1$.

Otherwise let $K=\{x\in B_E:\|Tx\|\ge(1-\delta)\Lambda\}$. As in \cite[Lemma~1]{JS}, a maximal $\delta\Lambda$-separated subset of $TB_E$ has at most $(1+2/\delta)^{\rank T}\le A^a$ points, by comparing volumes of disjoint open balls of radius $\delta\Lambda/2$ in $\ran T$ with the ball of radius $(1+\delta/2)\Lambda$. The closed balls of radius $\delta\Lambda$ about these points cover $TB_E$. If $x,y\in K$ have images in the same ball and $\|x-y\|\ge\varepsilon$, then by \eqref{eq:one-scale-midpoint}
\[
 \|Tx\|\le\left\|T\frac{x+y}{2}\right\|+\frac{\|Tx-Ty\|}{2}
 <(1-2\delta)\Lambda+\delta\Lambda=(1-\delta)\Lambda,
\]
a contradiction. Choosing one point of $K$ in each inverse image meeting $K$, we obtain an $\varepsilon$-net in $K$ of size at most $\lfloor A^a\rfloor$.

Extend the span of $F$ and this net to dimension $n'$. By induction an operator $S$ fixes this subspace, with $\rank S\le k_j(n')$ and $\|S\|\le\Lambda$. Thus $U=(T+S)/2$ fixes $F$ and has rank at most $k_{j+1}(n)$. For $x\in K$ choose a net point $y$ with $\|x-y\|\le\varepsilon$. Since $Sy=y$, we have $\|Sx\|\le1+\varepsilon\Lambda$. Using $\Lambda^{-1}<\lambda^{-1}=1-2\varepsilon$, we obtain
\[
 \|Ux\|\le\frac{\Lambda+1+\varepsilon\Lambda}{2}\le(1-\frac{\varepsilon}{2})\Lambda\le\beta\Lambda .
\]
On $B_E\setminus K$ we obtain from the definition of $K$ the same bound $\beta\Lambda$. Since $\Lambda>\lambda$, we have $\beta\Lambda=2\beta^{j+1}d_{4^{k_{j+1}(n)}}(E)$. This proves \eqref{eq:average-bound} at $j+1$.

To estimate the ranks, choose $C_A$ so that $\ell(3A^r)\le\ell(r)+C_A$ for $r\ge1$, using $3A^r\le2^{2^r}$ for all large $r$. We claim that
\[
 \ell(k_j(n))\le\ell(n)+s_j,\quad s_0=0,\quad s_{j+1}=2s_j+2C_A.
\]
Indeed, $k_j$ is nondecreasing and $k_j(n)\ge n$ by \eqref{eq:averaging-ranks}. Thus $n'\le3A^a$ and $k_{j+1}(n)\le2k_j(n')$. The induction step follows from
\[
 \ell(k_{j+1}(n))\le\ell(n')+s_j+C_A\le\ell(a)+s_j+2C_A .
\]
Since $4^r\le3A^r$ and $s_j=O_\lambda(2^j)$, we have $1+\log(1+\ell(4^{k_j(n)}))=O_{n,\lambda}(j+1)$. Since $k_j(n)\ge2^jn$, the growth assumption implies $\beta^j d_{4^{k_j(n)}}(E)=o((j+1)\beta^j)\to0$. Applying this estimate to the majorant, we can choose the same $j$ for all $E$ with this majorant, once $n$ and $\lambda$ are fixed. The required rank bound is then $k_j(n)$ by \eqref{eq:average-bound}.
\end{proof}

The condition on $d_2$ becomes more restrictive as $\lambda\downarrow1$. We use the lemma only at $\lambda=2$ and pass from MAP on an ultraproduct to uniform rank bounds on a family (cf.~\cite{Heinrich}).

\begin{lemma}\label{lem:uniform-metric}
Let $(b_n)$ be nondecreasing with $b_2<1+\delta_2$, where $\delta_2=1/512$, and $b_n=o(1+\log(1+\ell(n)))$. For each $\lambda>1$ all Banach spaces $Q$ over $\K$ satisfying $d_n(Q)\le b_n$ for $1\le n\le\dim Q$ have the $\lambda$-UAP with a common rank bound. More precisely, for each $n$ there is an integer $m_\lambda(n)$ depending only on $n$, $\lambda$ and $(b_p)$, valid for every such $Q$ over either field.
\end{lemma}

\begin{proof}
Suppose the assertion fails over $\mathbb R$ for some $\lambda>1$ and $n$. For each $k\ge n$ choose $Q_k$ and an $n$-dimensional $F_k\subset Q_k$ such that no operator of rank at most $k$ and norm at most $\lambda$ fixes $F_k$ pointwise. In particular $\dim Q_k>k$.

Let $\mathcal U$ be a free ultrafilter on these indices and $E=(Q_k)_{\mathcal U}$, with $\|[z_k]\|=\lim_{\mathcal U}\|z_k\|$. For each $p$, choose Auerbach bases $(u_{kj})_{j=1}^p$ of $p$-dimensional subspaces for $k\ge p$, setting $u_{kj}=0$ for $k<p$. Then $\|\sum_{j=1}^p a_j[u_{kj}]\|\ge\max_j|a_j|$, so $E$ is infinite dimensional. For any $p$ bounded sequences choose Hilbert norms between $\|\cdot\|$ and $b_p\|\cdot\|$ on the spans of their $k$th entries. Taking the ultralimit of the Gram matrices, we obtain the same comparison on the span of their classes, so $d_p(E)\le b_p$.

By the parallelogram identity, $\|x+y\|^2+\|x-y\|^2\le4b_2^2$ for $x,y\in B_E$. By Goldstine's theorem and weak-star lower semicontinuity the inequality holds also for $x\in B_E$ and $y\in B_{E^{**}}$. For $\|y\|=1$, $\sup_{x\in B_E}\|x+y\|=2$ by the same density argument. Thus $\dist(y,E)^2\le4b_2^2-4<1$ uniformly, which implies reflexivity by Riesz's lemma.

By Lemma~\ref{lem:one-scale-uap} with $\lambda=2$, $E$ has AP and hence MAP by reflexivity and \cite[Chap.~I, \S5, no.~2, Proposition~40, Corollary~2]{Grothendieck}. Also $(Q_k^*)_{\mathcal U}=E^*$ isometrically. Indeed the pairing $([f_k],[z_k])\mapsto\lim_{\mathcal U}f_k(z_k)$ induces an isometry into $E^*$ by taking almost norming vectors in each coordinate. Its range is closed and norming by Hahn--Banach. If it were proper, a nonzero element of $E^{**}=E$ would annihilate it, a contradiction.

Choose an Auerbach basis $(x_{kj})_{j=1}^n$ of $F_k$ and extend the biorthogonal functionals $f_{kj}$ to $Q_k$ with norm one. Put $x_j=[x_{kj}]$ and take $\eta>0$ with $1+(n+1)\eta<\lambda$. By MAP a finite-rank contraction $S$ satisfies $\|Sx_j-x_j\|<\eta$ for all $j$. Write $S$ as a sum of $r$ rank-one operators. Choosing representatives for the vectors and functionals, we obtain operators $S_k$ of rank at most $r$ with
\[
 S[z_k]=[S_kz_k],\quad \lim_{\mathcal U}\|S_k\|=\|S\|.
\]
For the equality of norms take unit vectors $u_k$ with $\|S_ku_k\|\ge\|S_k\|-1/k$. Since only finitely many vectors are involved, the following inequalities hold simultaneously on a member of $\mathcal U$. Choose $k\ge r+n$ in that set with $\|S_k\|<1+\eta$ and $\|S_kx_{kj}-x_{kj}\|<\eta$ for all $j$. Then
\[
 Tz=S_kz+\sum_{j=1}^n f_{kj}(z)(x_{kj}-S_kx_{kj})
\]
fixes $F_k$, has rank at most $k$ and has norm at most $1+(n+1)\eta$, a contradiction.

For complex $Q$ we have $d_p(Q_{\mathbb R})\le b_p$ by taking complex spans and using monotonicity of $(b_p)$. For a complex $n$-dimensional $F$ apply the real result in dimension $2n$ and take the complex-linear part \eqref{eq:linear-part}. It fixes $F$ without increasing the norm and has complex rank at most the original real rank. Thus if $m^{\mathbb R}_\lambda(n)$ denotes the real bound, we may take $m_\lambda(n)=\max\{m^{\mathbb R}_\lambda(n),m^{\mathbb R}_\lambda(2n)\}$.
\end{proof}

\begin{proof}[Proof of Theorem~\ref{main}]
For any admissible weights the space in \eqref{newnorm} is separable, reflexive and of type $2$. Indeed the physical layers have uniformly bounded type $2$ constants by Lemma~\ref{lem:layer-type}, $\log(2m_i)\le A_i$ and \eqref{wb-parameters}. The auxiliary blocks embed isometrically into spaces $\ell_q^N$ with $2\le q\le4$. For $\xi=\sum_j\varepsilon_j x_j$ in such a space, we obtain by concavity and \eqref{eq:fourth-rows}
\[
 \E\|\xi\|_q^2\le\left(\sum_s\E|\xi(s)|^q\right)^{\frac{2}{q}}
 \le\sqrt3\left\|\sum_j|x_j|^2\right\|_{\frac{q}{2}}
 \le\sqrt3\sum_j\|x_j\|_q^2 .
\]
The assertions follow by taking the $\ell_2$-sum of these finite-dimensional blocks and passing to closed subspaces. The dual of each such subspace $T$ has cotype $2$. Indeed, for $f_j\in T^*$ and $\sum_j\|x_j\|^2\le1$, we average over signs and apply Cauchy--Schwarz to obtain
\[
 \left|\sum_j f_j(x_j)\right|\le T_2(T)
 \left(\E\left\|\sum_j\varepsilon_j f_j\right\|^2\right)^{\frac{1}{2}}.
\]
Take the supremum over $(x_j)$.

For any prescribed sequence $a_n>1$ tending to infinity we shall also arrange $\Delta_n(X)\le a_n$ for all $n$ and $\Delta_n(X)=o(a_n)$. Set
\[
 c(n)=\min\Big\{\inf_{p\ge n}a_p,\,\inf_{p\ge n}g(p),\,1+\log(1+\ell(n))\Big\}.
\]
Apply Proposition~\ref{prop:slow-projections} with $m\mapsto c(\lfloor\sqrt m\rfloor)$, which tends to infinity, and denote the resulting space by $V$. By Lemma~\ref{lem:walsh-multipliers}, $M_{>h}$ is a bounded projection on $V$. Thus every tail $X=M_{>h}V$ is a closed subspace. By Lemma~\ref{lem:subquotient-comparison},
\[
 \Delta_n(X^*)=\Delta_n(X)\le d_{n^2}(X)\le d_{n^2}(V)=o(c(n)).
\]
Thus $d_{n^2}(X)\le a_n$ for all large $n$, uniformly in $h$. By \eqref{tail-euclidean} we may fix $h$ so that the same holds for the remaining $n$ and $d_4(X)<1+\delta_2$. In particular $d_{n^2}(X)=o(1+\log(1+\ell(n)))$ and $\Delta_n(X)=o(g(n))$. For $i>h$ we have $J_iR_i\subset X$, whence $d_{r_i}(X)\ge cW_i\to\infty$ by \eqref{eq:distorted-link}. Thus $d_n(X)$ and $d_n(X^*)$ tend to infinity by monotonicity and \eqref{eq:dual-comparison}.

Every finite-dimensional subspace of $M/N$ is itself a subquotient, by taking its inverse image in $M$. For $b_n=\Delta_n(X)=\Delta_n(X^*)$ we have $b_2\le d_4(X)<1+\delta_2$. Thus by Lemma~\ref{lem:uniform-metric} we may use the same rank bound for all subquotients of $X$ and $X^*$ at each $\lambda>1$. For a compact set $K$ in any of them, take a finite-rank operator $B$ of norm at most $\lambda$ fixing the span of a finite $\tau$-net in $K$. Then
\[
 \sup_{x\in K}\|\lambda^{-1}Bx-x\|\le2\tau+(1-\lambda^{-1})\sup_{x\in K}\|x\|.
\]
Letting $\tau\downarrow0$ and $\lambda\downarrow1$ proves MAP. In particular every closed subspace of $X$ or $X^*$ has MAP, so both spaces have HAP.

Finally fix $K\ge1$, let $Q=M_{>h}:V\to X$ and let $\iota:X\to V$ be the inclusion. As $Q\iota=I_X$, the weak operator continuous map $A\mapsto\iota A Q$ takes $\mathcal P_K(X)$ into $\mathcal P_{K\|Q\|}(V)$. Choose $m>h$ large enough for \eqref{eq:projection-separator} with bound $K\|Q\|$. Since $\iota QJ_m=J_m$, the functional $\varphi(A)=\sigma_m(\iota A Q)$ satisfies
\[
 \varphi(I_X)=1,\quad \sup_{P\in\mathcal P_K(X)}|\varphi(P)|\le\frac{1}{4} .
\]
This proves the required separation. For $A\in\mathcal L(X^*)$ the adjoint $A'$ acts on $X^{**}=X$, with $f(A'x)=(Af)(x)$. Hence $A\mapsto A'$ is weak operator continuous and takes $\mathcal P_K(X^*)$ into $\mathcal P_K(X)$. Thus $\varphi(A')$ separates the identity on $X^*$ in the same way. Neither space admits an FDD, since its partial sum projections would converge strongly to the identity.
\end{proof}

For $S=X$ or $X^*$, let $F$ be the span of the vectors tested in a basic weak operator neighborhood of $I_S$ disjoint from $\mathcal P_1(S)$. The least rank of an operator of norm at most $\lambda$ fixing $F$ tends to infinity as $\lambda\downarrow1$. Otherwise, along some $\lambda_j\downarrow1$ there would be such operators of rank at most a fixed $r$. By reflexivity a subnet converges in the weak operator topology to a contraction $T$ fixing $F$. The rank of $T$ is at most $r$, since all matrix minors of order $r+1$ still vanish in the limit. By the finite-dimensional mean ergodic theorem on $\ran T$, the averages $N^{-1}\sum_{j=1}^N T^j$ converge in norm to a contractive projection onto $\ker(I_S-T)\subset\ran T$. It fixes $F$ and so belongs to the chosen neighborhood, a contradiction.

\section{Spaces with neither HAP nor an FDD}\label{sec:joint}

We prove Theorem~\ref{thm:joint} by taking $H=U\oplus_2F\subset Z=U\oplus_2V$. The first summand determines the distortion. The second contains the subspace $F$ without CAP. We must ensure that passing from $U$ to $Z$ preserves the separation from finite-rank projections.

\subsection{Projections on a direct sum}
Let $X$ be the space in \eqref{newnorm} for any weights satisfying the conditions in Subsection~\ref{sec:links} and \eqref{eq:auxiliary-scales}. Put $X^{(h)}=M_{>h}X$ for integers $h\ge0$, with $X^{(0)}=X$. To include finite-dimensional summands, set $d_n(V)=d_{\dim V}(V)$ for $0<\dim V<n$ and $d_n(\{0\})=1$ in this section.

\begin{proposition}\label{cor:sum-stability}
Suppose $w_i d_{r_i}(V)=o(W_i)$. For each fixed $h\ge0$ and $K\ge1$, the identity on $X^{(h)}\oplus V$ lies outside the weak operator closure of the absolutely convex hull of $\mathcal P_K(X^{(h)}\oplus V)$. Here the coordinate maps of the direct sum are assumed bounded.
\end{proposition}

\begin{proof}
Write $Q=M_{>h}:X\to X^{(h)}$ and let $\iota:X^{(h)}\to X$ be the inclusion. For $P\in\mathcal P_K(X^{(h)}\oplus V)$ let $T=\iota P_{11}Q$. Then $T$ has finite rank and uniformly bounded norm. Since $P^2=P$ and $Q\iota=I_{X^{(h)}}$,
\[
 T-T^2=\iota P_{12}P_{21}Q .
\]
Szarek used this factorization through the second summand in \cite[Proposition~3.1]{Szarek}. Here $\mathcal D_i=L_i(T-T^2)J_i$ factors through $P_{21}QJ_iR_i\subset V$, of dimension at most $r_i$. Using a Hilbert comparison on this subspace and \eqref{maps}, we obtain
\[
 \gamma_2(\mathcal D_i)\le
 \|L_i\|\|\iota\|\|P_{12}\|\|P_{21}\|\|Q\|\|J_i\| d_{r_i}(V)
 \le C_{K,h}w_i d_{r_i}(V)=o(W_i),
\]
where $L_i$ and $J_i$ are taken relative to $\mathcal G_i$. For every $0<a<1$, we have by Lemma~\ref{lem:rigid-input}(2)
\[
 \frac{\kappa(\mathcal D_i)}{r_i}\le a+C(a)\frac{\gamma_2(\mathcal D_i)}{W_i}.
\]
Taking the upper limit in $i$ and then letting $a\downarrow0$, we obtain $\kappa(\mathcal D_i)=o(r_i)$ uniformly in $P$. By Proposition~\ref{projection-test}, $\sigma_i(\iota P_{11}Q)\to0$ uniformly in $P$. These functionals are weak operator continuous and take the value one at the identity for $i>h$, proving the assertion.
\end{proof}

\noindent\emph{Remark.}
Cai, Cheng, L.~Sun and Y.~Sun \cite[Theorem~1.1 and Corollary~1.4 of the revised manuscript]{CCSS} proved that if $V$ has HAP, then $V\oplus_2G$ has HAP for every Hilbert space $G$. If $V$ is also reflexive, every closed subspace of the sum has MAP in its inherited norm.

Let $X$ again denote the tail chosen in the proof of Theorem~\ref{main}. The preceding result applies to $X$ and $X^*$. For the two sums
\[
 S=X\oplus_2G\quad\text{and}\quad S=X^*\oplus_2G
\]
the identity $I_S$ also lies outside the weak operator closed absolutely convex hull of $\mathcal P_K(S)$ for each $K\ge1$. Indeed, apply Proposition~\ref{cor:sum-stability} to the chosen tail first with $V=G$ and then with $V=G^*$. Here $d_{r_i}(V)=1$ and $w_i/W_i\to0$. In the second case pass to adjoints, using $(X\oplus_2G^*)^*=X^*\oplus_2G$.

Adding the squared Hilbert norm on $G$ to the square of a Hilbert comparison on the first coordinate, we obtain $d_p(X\oplus_2G)=d_p(X)$. The same equality holds with $G^*$ in place of $G$. Hence by Lemma~\ref{lem:subquotient-comparison}, $\Delta_n(S)\le d_{n^2}(X)$ for both sums. By the choice of the tail, $d_4(X)<1+\delta_2$ and $d_{n^2}(X)=o(1+\log(1+\ell(n)))$. Lemma~\ref{lem:uniform-metric} applies with $b_n=d_{n^2}(X)$. As in the proof of Theorem~\ref{main}, all subquotients have MAP and, for each $\lambda>1$, the $\lambda$-UAP with a rank bound independent of $G$ and of the subquotient.

\subsection{Choice of the two summands}
We need a second rate small enough for Proposition~\ref{cor:sum-stability} and still large enough for Theorem~\ref{thm:profiles}.

\begin{lemma}\label{lem:smaller-growth}
Let $D$ satisfy the assumptions of Theorem~\ref{thm:profiles}. There is a function $D_-$ satisfying the same assumptions such that $D/D_-$ is nondecreasing and tends to infinity.
\end{lemma}
\begin{proof}
The measure $d\mu(u)=(\log u)/D(u)\,du$ on $[1,\infty)$ is finite. Put $f_b(s)=\sqrt{s}/(b+\sqrt{s})$ for $b,s>0$. By dominated convergence we may choose $b_j\ge2^j$ so that $\int f_{b_j}(D(u))\,d\mu(u)\le2^{-j}$. Let
\[
 h(s)=1+\sum_{j\ge1}f_{b_j}(s),\quad D_-(u)=\frac{D(u)}{h(D(u))}.
\]
As $f_{b_j}(s)\le2^{-j}\sqrt{s}$ and $0\le sf'_{b_j}(s)\le f_{b_j}(s)/2$, both the series and its derivative converge locally uniformly on $(0,\infty)$. Thus $h(s)\le1+\sqrt{s}$ and $0\le sh'(s)/h(s)\le1/2$. Each summand increases to one, so $h(s)\to\infty$. Moreover $\int h(D(u))\,d\mu(u)\le\mu([1,\infty))+1$. This proves the integral condition for $D_-$. Since $s/h(s)$ increases to infinity, so does $D_-$. For large $u$,
\[
 \frac{uD_-'(u)}{D_-(u)}=\frac{uD'(u)}{D(u)}
 \left(1-\frac{D(u)h'(D(u))}{h(D(u))}\right),
\]
so $D_-$ satisfies the same logarithmic derivative bound as $D$.
\end{proof}

\begin{proof}[Proof of Theorem~\ref{thm:joint}]
Apply Theorem~\ref{thm:profiles} with $D_-$ from Lemma~\ref{lem:smaller-growth}. We obtain a separable reflexive space $V$ of type $2$ with MAP and $d_n(V)\asymp_{D_-}D_-(L(n))$, containing a closed subspace $F$ such that $F$ and $F^*$ fail CAP.

For the first summand use the ranks $r_i=2^{2^{i^2+5}}$ of Subsection~\ref{sec:links}. Put $s_i=L(r_i)$, $\chi=D/D_-$ and
\[
 W_i=\min\{r_i^{\frac{1}{4}},\,2+D(s_i)\}.
\]
Since $s_i=(\log 2)i^2+O(1)$ and $D(s_i)=O_D(s_i^B)$ by \eqref{eq:profile-comparison}, eventually $W_i=2+D(s_i)$. Hence $\log W_i=O_D(\log(i+1))$, and $\log r_{i-1}/\log r_i=2^{1-2i}$ implies the last bound in \eqref{eq:auxiliary-scales}. Set
\[
 v_i=2+\min\{\log(i+2),\,W_i^{\frac{1}{4}},\,\chi(s_i)^{\frac{1}{2}}\},\quad
 w_1=2,\quad w_{i+1}=\min\{v_{i+1},\,\frac{3w_i}{2}\}.
\]
Since $v_i$ increases to infinity, $w_i$ is nondecreasing and unbounded. Indeed, boundedness would force $w_{i+1}=3w_i/2$ eventually. As $w_i\le v_i$, we have $w_i\le2+\log(i+2)$, $w_i^3=o(W_i)$ and $w_i=o(\chi(s_i))$. Thus the weights are admissible and
\[
 \frac{w_i d_{r_i}(V)}{W_i}\le C_{D_-}\frac{w_iD_-(s_i)}{W_i}
 \le C_{D_-}\frac{w_i}{\chi(s_i)}\to0
\]
for large $i$.

Let $U$ be the space in \eqref{newnorm} with these weights. It is separable, reflexive and of type $2$ as in the proof of Theorem~\ref{main}, and has MAP by Proposition~\ref{geom}. Since $s_i/s_{i-1}\to1$, it follows from \eqref{eq:profile-comparison} that $D(s_i)/D(s_{i-1})\to1$. For $r_{i-1}<n\le r_i$ and $i$ large, both $W_{i-1}$ and $W_i$ therefore have order $D(L(n))$. By \eqref{eq:auxiliary-distortion},
\[
 cW_{i-1}\le d_{r_{i-1}}(U)\le d_n(U)\le C\max\{w_{i+1},W_i\}.
\]
As $w_{i+1}\le3w_i/2=o(W_i)$, this yields $d_n(U)\asymp_D D(L(n))$.

Set
\[
 Z=U\oplus_2V,\quad H=U\oplus_2F .
\]
Both spaces are separable, reflexive and of type $2$. Taking direct sums of finite-rank contractions approximating the two identities, we obtain a net of finite-rank contractions converging strongly to $I_Z$. By reflexivity the adjoints converge to $I_{Z^*}$ in the weak operator topology. The weak and strong operator closures of a convex set coincide by Hahn--Banach. Taking convex combinations, we obtain MAP on $Z^*$ as well. Proposition~\ref{cor:sum-stability} with $h=0$ yields the separation on $Z$, and passage to adjoints as in the proof of Theorem~\ref{main} yields it on $Z^*$.

If $H$ or $H^*$ had CAP, compressing compact approximants to the second coordinate would imply CAP on $F$ or $F^*$, respectively. Thus neither space has CAP. The asserted separation follows for each $S\in\{H,H^*\}$. Otherwise the same convexity argument would place $I_S$ in the strong operator closure of finite-rank operators of norm at most $K$. Uniform convergence on compact sets would follow by a finite net argument, contrary to failure of CAP. Hence none of the four spaces admits an FDD.

Finally, on each $n$-dimensional subspace of $Z$ we take Hilbert comparisons on the two coordinate images and add their squares. Since each image has dimension at most $n$, this proves the upper estimate for $d_n(Z)$ in
\[
 d_n(U)\le d_n(H)\le d_n(Z)=\max\{d_n(U),d_n(V)\}.
\]
The reverse estimate for $d_n(Z)$ follows from the isometric inclusions. Since $d_n(V)=o(D(L(n)))$, we have $d_n(H)\asymp_D d_n(Z)\asymp_D D(L(n))$. Corollary~\ref{cor:transfer} applies as in the proof of Theorem~\ref{thm:profiles}.
\end{proof}

\medskip
\noindent\emph{The growth condition.}
Applying Theorem~\ref{thm:joint} to $D_*$ from Remark~\ref{rem:single-rate} gives a single pair $H\subset Z$ for which $d_n(S)=o(\Phi_\rho(n))$ for $S=H,H^*,Z,Z^*$ and every $\rho>1$.

Our construction gives a Banach space $V$ without HAP such that
\[
 d_n(V)=o((\log\log n)^{1+\varepsilon})
 \quad\text{for every }\varepsilon>0.
\]
The summability condition in \eqref{eq:intro-profile}
prevents us from reaching the order $\log\log n$
with the present choice of parameters.
This leads to the following question.

\emph{Does every Banach space $V$ with $d_n(V)=O(\log\log n)$ have HAP?}

~~\\

\noindent{\bf AI Statement.} During the preparation of this paper, the authors used AI tools to assist in developing the proof strategies, and improve the language and exposition.  GPT-6.2 Astra were used to complete the proofs. Suggestions from these AI interactions were subsequently examined, reformulated, incorporated into the manuscript and independently verified by the authors. The authors take full responsibility for all mathematical content in the final manuscript.

\end{document}